\documentclass[hidelinks,onefignum,onetabnum]{siamart251216}
\usepackage{amssymb}
\usepackage{amsfonts}
\usepackage{mathtools}
\usepackage{stmaryrd}
\usepackage{bm}
\usepackage{tikz}
\usepackage{graphicx}
\usepackage[normalem]{ulem}
\newsiamremark{remark}{Remark}
\DeclarePairedDelimiter{\normtriple}{\interleave}{\interleave}
\DeclareMathOperator{\curl}{\mathbf{curl}}

\headers{Stability and convergence of spherical PMLs}{J. Shi and H. Wu}
\author{Jian Shi \thanks{Department of Mathematics, Nanjing University,
Nanjing 210093, China 
  (\email{mathshi@nju.edu.cn}).} \and 
  Haijun Wu \thanks{Department of Mathematics, Nanjing University,
Nanjing 210093, China
(\email{hjw@nju.edu.cn}).}
  }

 \title{Wavenumber-explicit stability and convergence analysis of spherical perfectly matched layer problems for wave scattering\thanks{\funding{This work was supported in part by the National Key Research and Development Project of China (Grant No.  2024YFA1012600). 
The research of the second author was supported
in part by NSF of China
(Nos. 12171238 and 12261160361).}}}

\newif\ifshowconst
\showconsttrue       
\newif\ifshowendp
\showendpfalse

\begin{document}
\maketitle
\begin{abstract}
This paper establishes wavenumber-explicit stability and exponential convergence
for spherical perfectly matched layer (PML) truncations of the
three-dimensional Helmholtz and Maxwell equations. The obtained results hold for any
bounded, nonnegative, nondecreasing absorption function with positive absorption strength (i.e., the integral of the absorption function across the PML), without any further assumptions on the PML parameters. 
First, the stability estimates in energy norms for both truncated PML problems are of optimal order in the wavenumber $\kappa$ and hold even when the source is
nonzero in the PML layer, and their inf-sup constants  are all of optimal order $O(\kappa^{-1})$. 
Second, for sources supported in the physical domain, the PML truncation
error bounds in energy norms are proved to be of order
$O(\kappa^{-1}e^{-2\kappa d})$, where $d>0$ is determined
by the absorption strength and the PML geometry. A numerical example  indicates both
the exponential rate and the $\kappa$-dependent
prefactor are asymptotically optimal. The 
error bounds imply that the truncated PML solutions converge exponentially to the scattering solutions as $\kappa d$ increases.
\end{abstract}

\begin{keywords}
perfectly matched layer, scattering problems,
stability, convergence.
\end{keywords}

\begin{MSCcodes}
65N12, 65N15, 35J05, 35Q61
\end{MSCcodes}

\section{Introduction}\label{sec:introduction}
In this paper, we study the spherical perfectly matched layer (PML) methods for the time-harmonic Helmholtz scattering problem%
\begin{subequations}
\label{Helmholtz equations}
\begin{align}
&-\Delta u -\kappa^2 u=f\quad \text{in}\  \mathbb{R}^3, 
\label{Helmholtz equation 1}\\
&\lim_{r\to \infty}\int_{\partial B_r}\left|\partial_r u-\mathbf i \kappa u\right|^2=0,
\label{Helmholtz equation 2}
\end{align}
\end{subequations}
and 
for the time-harmonic Maxwell scattering problem
\begin{subequations}\label{Maxwell equations}
\begin{align}
&\curl \,\curl \,\bm{E} -\kappa^2 \bm{E}=\bm{f}\quad \text{in}\  \mathbb{R}^3, \label{Maxwell equation 1}\\
&\lim_{r\to \infty}\int_{\partial B_r}\left|\curl \,\bm{E}\times \hat{\bm{x}}-\mathbf i \kappa\bm E\right|^2=0,
\label{Maxwell equation 2}
\end{align}
\end{subequations}
where $\kappa$ is the wavenumber and  $r=|\bm x|$ with $\hat{\bm x}=\bm x/r$. The sources
$f\in L^2(\mathbb{R}^3)$ and $\bm f\in\bm L^2(\mathbb R^3)$ are assumed to be supported in $B_R:=\{\bm{x}\in\mathbb{R}^3: |\bm{x}|< R\}$. 

The PML method was  first proposed by B\'erenger in \cite{MR1294924}  for time-domain electromagnetic wave propagation whose main idea is to surround the physical domain with an artificial
absorbing layer that attenuates outgoing waves without reflection. In practice, the absorbing layer is  directly truncated using homogeneous
Dirichlet or perfect electric conductor boundary conditions for the acoustic or electromagnetic problem, respectively. For an overview of PML structures, we refer to Turkel and Yefet \cite{MR1644675}, Teixeira and Chew \cite{Chew1} and B\'erenger \cite{berenger2022perfectly}. 

We are concerned with two fundamental issues of the PML method:
\begin{itemize}
\item Stability of the truncated PML problem, which is essential
for establishing its well-posedness and analyzing numerical
discretizations.
\item Convergence of the truncated PML problem, as an approximation
to the original scattering problem.
\end{itemize}

These two issues have been extensively studied in the literature. Chen and Liu \cite{MR2177884} and Bao and Wu \cite{MR2192334}
proved exponential convergence
for the Helmholtz and Maxwell PML truncations, respectively. 
We also refer to Chen and Chen \cite{ChenChen2008} for
exponential convergence estimates for the Maxwell PML
truncation in obstacle scattering. 
Bramble and Pasciak \cite{MR2291829,MR2926536,MR3023309}
established stability and exponential convergence of the
truncated PML problem for acoustic and electromagnetic
scattering using variational arguments and exponential
decay estimates for the scattering solution in PML layers. For the related results we also refer to
\cite{MR2684356,MR3522967} for elastic wave scattering, and \cite{MR2763660, MR3690652}
for acoustic and electromagnetic scattering in two-layered
media.  

For truncated PML problems with large wavenumber, a further question people focus on
is how the stability and convergence estimates depend on
the wavenumber. For the uniaxial PML truncation, in two-dimensional Helmholtz problems, Chen and Xiang \cite{MR3085122} obtained an inf-sup lower
bound of order $\kappa^{-3/2}$; and recently for the piecewise constant absorption functions,  Wang and Zheng \cite{WangZheng2026}
established wavenumber-explicit stability with an inf-sup
constant of optimal order $O(\kappa^{-1})$.
For the radial PML truncation,  
with the piecewise constant PML absorption function, Li and Wu \cite{MR3899165} and Shi, Li, and Wu \cite{ShiLiWu2026SphericalPML} established wavenumber-explicit
stability and proved the optimal inf-sup constant is of order $O(\kappa^{-1})$ for the Helmholtz and Maxwell PML truncations, respectively;  and for a class of $C^2$ smooth absorption functions, Galkowski, Lafontaine, and Spence
\cite{GalkowskiLafontaineSpence2023PML} established
wavenumber-explicit stability and exponential convergence
of the Helmholtz PML truncation at large wavenumbers.

In this paper, we first extend the spherical PML stability results in \cite{MR3899165,ShiLiWu2026SphericalPML} from piecewise constant PML absorption functions to general absorption functions, while removing all additional restrictions on the PML parameters imposed in those works. To be precise, let the PML surround $\Omega=B_R$ and be truncated at $\hat R>R$, and let
$\sigma\in L^\infty$ be any nonnegative and  nondecreasing absorption function. Denote by $\hat S:=\int_R^{\hat R}\sigma(r)\mathrm{d} r$  the absorption strength of the PML. In practice, one must have $\hat S>0$, otherwise, no PML any more. Then the following optimal-order stability estimates are proved for both truncated PML problems on the whole computation domain $\mathcal{D}:=B_{\hat R}$:
\begin{align*}
\kappa\|\hat u\|_{L^2(\mathcal{D})}+\|\nabla\hat u\|_{\bm L^2(\mathcal{D})}
&\lesssim\|f\|_{L^2(\mathcal{D})}, \quad\text{ (Helmholtz),}
\\
\kappa\|\hat{\bm E}\|_{\bm L^2(\mathcal{D})}
+\|\curl \hat{\bm E}\|_{\bm L^2(\mathcal{D})}
&\lesssim\|\bm f\|_{\bm L^2(\mathcal{D})}, \quad\text{ (Maxwell)}.
\end{align*}
As consequences of the above estimates, we obtain that the inf-sup constants of both truncated PML problems are of optimal order $O(\kappa^{-1})$.  One main difficulty of the analysis  (where the source terms are allowed to be nonzero in the PML layers) is that in contrast to the piecewise constant PML absorption function, a general $\sigma$, for example, for fixed $\sigma_0>0$, $\mu>0$ and $\hat{R}>R$,
\begin{equation}\label{power-profile}
\sigma(r)=
\begin{cases}
0,&0\leq r\leq R,\\
\sigma_0\left(\dfrac{r-R}{\hat R-R}\right)^\mu,
&R<r\leq\hat R,
\end{cases}
\end{equation}
 does not provide  a positive lower bound near the PML interface $r=R$. This makes it hard to establish coercivity for the Dirichlet problem in the PML layer without imposing a restrictive assumption on PML parameters we seek to avoid. To overcome this difficulty, we instead analyze the series representation of the truncated PML solution by developing estimates for Bessel functions
 $J_\nu(\nu z)$ and Hankel functions $H_\nu^{(1)}(\nu z)$, as given in Lemma \ref{Theorem:quadrant-Bessel-bound} below. 
To our knowledge, the estimates are new and allow us to retain the optimal $\kappa$-dependence stability uniformly for modes of the truncated PML solutions. We also derive uniform estimates in the first
quadrant (see Lemma~\ref{lemma:power-sector-reflection}) for
\[
\text{in the Helmholtz case,}\quad \frac{h_l(z)}{j_l(z)}
\quad\text{and in the Maxwell case,}\quad
\frac{h_l(z)+zh_l'(z)}{j_l(z)+zj_l'(z)},
\]
where $j_l(z)$ and $h_l(z)$ denote the spherical Bessel and Hankel functions of the first kind, respectively. These estimates further relax the assumptions on PML parameters. 

Second, for sources supported in $\Omega$, we obtain exponential convergence results for both truncated PML problems. In fact, we prove that the  errors between the truncated PML solutions and  the corresponding original scattering solutions in energy norms are bounded by $O(\kappa^{-1}e^{-2\kappa d})$, where $d$ is defined in \eqref{notation: S d}. More precisely, 
\begin{align*}
\kappa\|\hat u-u\|_{L^2(B_R)}
+\|\nabla(\hat u-u)\|_{\bm L^2(B_R)}&\lesssim 
\kappa^{-1}e^{-2\kappa d}
\|f\|_{L^2(B_R)},\quad \text{(Helmholtz)},\\
\kappa\|\hat{\bm{E}}-\bm{E}\|_{\bm{L}^2(B_R)}+\|\curl (\hat{\bm{E}}-\bm{E})\|_{\bm{L}^2(B_R)}&\lesssim 
\kappa^{-1}e^{-2\kappa d}
\|\bm f\|_{\bm{L}^2(B_R)},\quad \text{(Maxwell)}.
\end{align*}
The key tool for
 the convergence analysis is to establish an analogue of
Chen and Liu's Hankel estimate \cite[Lemma~2.2]{MR2177884} for the exponential factor, 
and characterize when equality holds (see Lemma~\ref{lem:phase-gap-real-endpoint} below). Together with the above-mentioned estimates for Bessel
functions, this leads to desired estimates.
Due to the equality case, we further construct a single-mode example that attains the order $\kappa^{-1}e^{-2\kappa d}$ along a sequence of wavenumbers tending to infinity. This shows that both the exponential decay rate $e^{-2\kappa d}$ and the wavenumber dependence $\kappa^{-1}$ of the prefactor are asymptotically optimal. 

The remainder of this paper is organized as follows. Section~\ref{sec:power-model} formulates the truncated PML problems and states the main results. Section~\ref{sec:bessel} develops the related estimates of the Bessel functions used in the analysis. Sections~\ref{sec:stability} and \ref{sec:convergence} prove stability and exponential convergence, respectively, for the Helmholtz and Maxwell PML problems. Appendices~\ref{app:phase-estimates} and~\ref{app:kernel-routes} contain the proofs of the estimate for  the auxiliary function (Lemma~\ref{lem:phase-gap-real-endpoint}) and the uniform Bessel bounds (Lemma~\ref{Theorem:quadrant-Bessel-bound}), respectively.

Without loss of generality, assume that $\kappa \gtrsim 1$. The notation $A\lesssim B$, or equivalently $B\gtrsim A$, means that $A\leq CB$ for some general constant $C>0$ independent of \(\kappa\). If $A\lesssim B$ and $A\gtrsim B$,  write $A\eqsim B$. 

\section{PML and main results}\label{sec:power-model} In this section, we introduce the truncated PML problems and present the results of stability and convergence.
\subsection{The PML formulations} 
 Let $\Omega=B_R\subset\mathbb R^3$ and let $\hat{R}>R$. The spherical PML method is to surround $\Omega$ by a PML  layer
 $
 \hat{\Omega}=\{\bm{x}\in\mathbb{R}^3: R<|\bm{x}|<\hat{R}\}, 
 $
which is implemented by the radial complex coordinate stretching \cite{TeixeiraChew1997,MR2192334}
\begin{align*}
\tilde{r}(r)=r\beta(r)=\int_0^r \alpha(t)\,\mathrm{d}t,\ \ \text{with}\quad \alpha(r)=1+\mathbf{i} \sigma(r),
\end{align*}
where the absorption function $\sigma\in L^\infty(0,\hat R)$ is  nonnegative and
nondecreasing, with
\begin{equation}\label{general sigma}
\sigma(r)=0\quad\text{for }0\leq r\leq R,
\quad \text{and}\quad
 \hat S:=\int_R^{\hat R}\sigma(t)\,\mathrm{d}t>0.
\end{equation}
In practice, the above assumptions are almost minimal requirements and are easy to implement, for example, via the power functions \eqref{power-profile} or a piecewise constant function.

 Denote $\tilde{\bm x}(\bm x):=\tilde{r}\hat{\bm x}$. 
The Jacobian matrix  and its determinant are
\begin{equation}\label{eq:BJ}
\mathbb B=\frac{\partial\tilde{\bm x}}{\partial\bm x}
=H\operatorname{diag}(\alpha,\beta,\beta)H^T,
\qquad J=\det\mathbb B=\alpha\beta^2,
\end{equation}
 where in the spherical coordinates $(r,\theta,\phi)$,
\begin{equation}\label{eq:H}
H=\begin{pmatrix}
\sin\theta\cos\phi&\cos\theta\cos\phi&-\sin\phi\\
\sin\theta\sin\phi&\cos\theta\sin\phi&\cos\phi\\
\cos\theta&-\sin\theta&0
\end{pmatrix},\qquad H^TH=I.
\end{equation}
Denote  $\mathbb A:=J^{-1}\mathbb B^T\mathbb B$. The following lemma gives some properties of $\mathbb A$.
\begin{lemma}\label{lemma:power-coefficients}
The matrices $\mathbb A$ and $\mathbb A^{-1}$ are  symmetric
and bounded. Their real parts are uniformly positive
definite. In particular, 
\begin{equation}\label{eqAA-1L2}
c_A\|\bm v\|_{\bm L^2(\mathcal{D})}^2
\leq\Re(\mathbb A^{\pm1}\bm v,\bm v)
\leq C_A\|\bm v\|_{\bm L^2(\mathcal{D})}^2 .
\end{equation}
\end{lemma}

We now introduce the PML truncated problems for Helmholtz  equations
\begin{subequations}\label{eq:helmholtz}
\begin{align}
-\mathbf{div}(\mathbb A^{-1}\nabla\hat u)-\kappa^2J\hat u&=f,\quad \text{in }\mathcal{D}:=B_{\hat{R}},\\
\hat u&=0,\quad \text{on }\hat\Gamma:=\partial \mathcal{D},
\end{align}
\end{subequations}
and for Maxwell equations
\begin{subequations}\label{eq:maxwell}
\begin{align}
\curl (\mathbb A\curl \,\hat{\bm E})
-\kappa^2\mathbb A^{-1}\hat{\bm E}
&=\bm f,\quad \text{in }\mathcal D,\label{stretched Maxwell equation 1}\\
\hat{\bm E}\times\hat{\bm x}
&=\bm0,\quad \text{on }\hat\Gamma.\label{stretched Maxwell equation 2}
\end{align}
\end{subequations}
The variational formulation for  \eqref{eq:helmholtz} reads: find $\hat{u}\in H_0^1(\mathcal{D})$ such that
\begin{align}\label{variational formulation of Helmholtz-PML}
a(\hat{u},v)=(f,v)\quad \forall\ v\in H_0^1(\mathcal{D}),
\end{align}
and for \eqref{eq:maxwell}, reads: find $\hat{\bm E}\in \bm{H}_0(\curl,\mathcal{D})$ such that
\begin{align}\label{variational formulation of Maxwell-PML}
\mathfrak{a}(\hat{\bm E},\bm{v})=(\bm f, \bm v),\quad \forall\ \bm{v}\in \bm{H}_0(\curl,\mathcal D),
\end{align}
where
\begin{align}
a(u,v):&=(\mathbb A^{-1}\nabla u,\nabla v)
-\kappa^2(Ju,v), &&\forall\ u,v\in H_0^1(\mathcal D)\\
\mathfrak{a}(\bm{u},\bm{v}):&=(\mathbb{A}\curl \bm u,\curl \bm v)-\kappa^2(\mathbb{A}^{-1}\bm u, \bm v), &&\forall\ \bm u, \bm v\in \bm{H}_0(\curl,\mathcal D).
\end{align}

\subsection{Main results} The following notation are used. Denote $\tilde{\hat{R}}\!:=\!\hat{R}\!+\!\mathbf{i}\hat{S}$ and %
\begin{equation}\label{notation: S d}
d:=\hat{S}\sqrt{1-R^2/\big|\tilde{\hat{R}}\big|^2},\quad \text{and}\quad S(r):=\int_0^r\sigma(t)\,\mathrm{d}t,\quad \text{with }\hat{S}=S(\hat{R}).
\end{equation}
The following four theorems are the main results of this paper.
\begin{theorem}\label{thm:Helmholtz-stability}
Let $\hat u$ be the solution to \eqref{eq:helmholtz} with $f\in L^2(\mathcal D)$. Then
\begin{equation}\label{eq:H-stability}
\kappa\|\hat u\|_{L^2(\mathcal{D})}+\|\nabla\hat u\|_{\bm L^2(\mathcal{D})}
\lesssim\|f\|_{L^2(\mathcal{D})}.
\end{equation}
\end{theorem}
\begin{theorem}\label{thm:Maxwell-stability}
Let $\hat{\bm E}$ be the solution to \eqref{eq:maxwell} with $\bm f\in\bm L^2(\mathcal D)$. Then
\begin{equation}\label{EL2stab}
\kappa\|\hat{\bm E}\|_{\bm L^2(\mathcal{D})}
+\|\curl \hat{\bm E}\|_{\bm L^2(\mathcal{D})}
\lesssim\|\bm f\|_{\bm L^2(\mathcal{D})}.
\end{equation}
\end{theorem}
\begin{remark} Denote $\normtriple{\cdot}^2\!=\!\kappa^2\|\cdot\|_{L^2(\mathcal{D})}^2+\|D \cdot\|_{\bm{L}^2(\mathcal {D})}^2$ where $D$ represents $\nabla$ and $\curl $ in the case of Helmholtz and Maxwell, respectively. 
Following the proofs of \cite[Theorem 3.5]{MR3899165} and \cite[Theorem 3.4]{ShiLiWu2026SphericalPML}, a direct corollary of Theorems \ref{thm:Helmholtz-stability}-\ref{thm:Maxwell-stability} is that
\begin{corollary}\label{cor:inf-sup}
There hold the inf-sup estimates
\begin{align}\label{inf-sup: Helmholtz}
\inf_{0\neq u\in H_0^1(\mathcal D)}
\sup_{0\neq v\in H_0^1(\mathcal D)}
\frac{|a(u,v)|}{\normtriple{u}\normtriple{v}}
&\eqsim\kappa^{-1},\\
\label{inf-sup: Maxwell}
\inf_{\bm 0\neq \bm u\in\bm H_0(\curl,\mathcal D)}
\sup_{\bm 0\neq \bm v\in\bm H_0(\curl,\mathcal D)}
\frac{|\mathfrak{a}(\bm u,\bm v)|}
{\normtriple{\bm u}\normtriple{\bm v}}
&\eqsim\kappa^{-1}.
\end{align}
Consequently, both variational problems
\eqref{variational formulation of Helmholtz-PML} and
\eqref{variational formulation of Maxwell-PML}
are uniquely solvable.
\end{corollary}
We also remark that both inf-sup constants are of optimal order
$\kappa^{-1}$ and that the inf-sup conditions hold without assumptions on the PML parameters imposed in
\cite{MR3899165,ShiLiWu2026SphericalPML}.
\end{remark}

Due to  the difference estimate for $\Re\xi$ in Lemma \ref{lem:phase-gap-real-endpoint}, we further conclude that
\begin{theorem}\label{thm:Helmholtz-exponential-error}
Let $u$ and $\hat u$ solve
\eqref{Helmholtz equations} and \eqref{eq:helmholtz}, respectively.
Then
\begin{equation}\label{Helmholtz-exponential-error}
\begin{aligned}
\kappa\|\hat u-u\|_{L^2(B_R)}
+\|\nabla(\hat u-u)\|_{\bm L^2(B_R)}\lesssim 
\kappa^{-1}e^{-2\kappa d}
\|f\|_{L^2(B_R)},
\end{aligned}
\end{equation}
\end{theorem}
\begin{theorem}\label{thm:Maxwell-exponential-error}
Let $\bm{E}$ and $\hat{\bm{E}}$ solve \eqref{Maxwell equations} and \eqref{eq:maxwell}, respectively. Then
\begin{align}\label{maxwell-convergence-f}
\kappa\|\hat{\bm{E}}-\bm{E}\|_{\bm{L}^2(B_R)}+\|\curl (\hat{\bm{E}}-\bm{E})\|_{\bm{L}^2(B_R)}\lesssim 
\kappa^{-1}e^{-2\kappa d}
\|\bm f\|_{\bm{L}^2(B_R)}.
\end{align}
\end{theorem}
\begin{remark}
(i) In Theorems \ref{thm:Helmholtz-exponential-error}-\ref{thm:Maxwell-exponential-error}, the sources $f$ and $\bm f$ are required to be supported in $B_R$, $d$ is defined in \eqref{notation: S d} and
the implied constants are independent of $\kappa$ but may depend on $\sigma$, $\hat{R}$, $R$ with at most polynomial growth. 
The results imply that, the PML truncation errors decay exponentially as $\kappa d$ increases.

(ii) The convergence results are in terms of the sources' $L^2$-norm.
However, analogous
estimates in terms of $\|u\|_{H^{1/2}(\Gamma_R)}$
and $\|\bm E\|_{\bm H^{1/2}(\Gamma_R)}$
can also be derived by adapting the modal analysis in Section~\ref{sec:convergence} but determining the outgoing modal
coefficients from the corresponding boundary traces and
 with the additional assumption
$\operatorname{supp}\bm f\Subset B_R$ in the Maxwell case to ensure the regularity.

(iii) The numerical example in Section~\ref{subsec:helmholtz-truncation-sharpness} indicates the factor $\kappa^{-1}e^{-2\kappa d}$ is asymptotically optimal. 
For related convergence estimates, see \cite{MR2177884,MR3899165, GalkowskiLafontaineSpence2023PML} for the Helmholtz PML truncation and \cite{MR2192334,ChenChen2008} for the Maxwell PML truncation.
\end{remark}

Finally, we point out that the stability and convergence analysis can be readily extended to the
2D Helmholtz problem with a circular PML and may be useful to deal with the scattering problems with a star-shaped Lipschitz obstacle.

\section{Estimates of Bessel functions}\label{sec:bessel} In this section, we present several preliminaries which play a key role in the subsequent analysis of stability and convergence.

Denote $\mathbb C_{++}:=\{z\in\mathbb C:\Re z>0,\ \Im z>0\}.$
Let $z^{1/2}$ denote the branch of $\sqrt z$ such that
$\Re(z^{1/2})\geq0$. For $z=z_1+\mathbf{i} z_2\in \mathbb{C}\setminus(-\infty,0]$,
\begin{equation}\label{power-square-root-convention}
z^{1/2}
=\sqrt{\frac{|z|+z_1}{2}}
+\mathbf{i}\operatorname{sgn}(z_2)\sqrt{\frac{|z|-z_1}{2}}.
\end{equation}
On the negative real axis, denote $z^{1/2}:=\lim_{\varepsilon\to0^-}(z+\mathbf{i}\varepsilon)^{1/2}$. 
And let $$\ln z=\ln|z|+\mathbf{i}\arg z,\quad \text{with}\ -\pi<\arg z<\pi.$$
\subsection{The auxiliary function $\xi$}To state the Bessel estimates, we introduce the following auxiliary function
used in the large-order expansions of Bessel functions
\cite{Olver1997}:
\begin{equation}\label{power-phase}
\xi(z):=\int_z^1\frac{\sqrt{1-t^2}}{t}\,\mathrm{d}t=\ln\frac{1+\sqrt{1-z^2}}z-\sqrt{1-z^2},\quad \forall\ z\in\mathbb{C}_{++}.
\end{equation}
The function $\xi$ is analytic in $\mathbb C_{++}$ and admits
a continuously differentiable extension to $\overline{\mathbb C_{++}}\setminus\{0\}$,
also denoted by $\xi$. 
In particular, 
its values on the positive real axis are
\begin{equation}\label{power-phase-real}
\xi(x)=
\begin{cases}
\displaystyle
\ln\frac{1+\sqrt{1-x^2}}x-\sqrt{1-x^2},
&0<x\leq1,\\[6pt]
\displaystyle
\mathbf{i}\bigl(\sqrt{x^2-1}-\operatorname{arcsec}x\bigr),
&x>1.
\end{cases}
\end{equation}
The following lemma gives a difference estimate of $\Re\xi$.
\begin{lemma}\label{lem:phase-gap-real-endpoint}
For every $z\in\overline{\mathbb C_{++}}\setminus\{0\}$ and
$\Theta\in\mathbb R$ satisfying $0<\Theta\leq|z|$, we have
\begin{align}\label{phase-gap-real-endpoint}
\Re\bigl[\xi(\Theta)-\xi(z)\bigr]
\geq \max\left\{\Im z\sqrt{1-\frac{\Theta^2}{|z|^2}},\ \left(1-\frac{\Theta}{|z|}\right)
\Re\sqrt{1-z^2}\right\}.
\end{align}
\end{lemma}
\begin{proof}
The proof is deferred to Appendix \ref{app:phase-estimates}.
\end{proof}
\begin{remark}\label{rem:phase-gap-equality} Denote $t(w)\!:=\!\left|(1+\sqrt{1-w^2})/w\right|$. In \eqref{phase-gap-real-endpoint}, the first lower bound is attained
if and only if $t(\Theta)=t(z)$; the second is attained if and only
if $t(\Theta)=t(z)$ and $\Im z=0$. The calculation is straightforward and omitted in the proof.
\end{remark}

\subsection{Bessel estimates}
\begin{lemma}\label{Theorem:quadrant-Bessel-bound}
Uniformly for  $\nu\geq 1/2$ and every $z\in \overline{\mathbb C_{++}}\backslash \{0, 1\}$, we have
\begin{align}
|J_\nu(\nu z)|
&\leq C\nu^{-1/2}|1-z^2|^{-1/4}e^{-\nu\Re\xi(z)},
\label{routeB-J}\\
|H_\nu^{(1)}(\nu z)|
&\leq C\nu^{-1/2}|1-z^2|^{-1/4}e^{\nu\Re\xi(z)},
\label{routeB-H}
\end{align}
where the constant $C$ is independent of $\nu$ and $z$.
\end{lemma}
\begin{proof}
To avoid interrupting the thread, the proof is deferred to
Appendix~\ref{app:kernel-routes}.
\end{proof}
\begin{remark}
We note that the constants in Lemma \ref{Theorem:quadrant-Bessel-bound} are not expected to be sharp since they come from the uniform asymptotic expansions of Bessel functions.
Numerical results suggest the optimal
constants for 
\eqref{routeB-J} and \eqref{routeB-H} are $0.7978845608\approx\sqrt{2/\pi}$  and
$0.9301913671\approx \sqrt{e/\pi}$, respectively.
Determining the optimal constants appears difficult and is unnecessary
for our purposes, so we do not pursue this here.
\end{remark}

For $l\in\mathbb N_0$, let $j_l$ and $h_l=h_l^{(1)}$ denote
the spherical Bessel and Hankel functions of the first kind, respectively.
From
\cite[Eqs.~(10.47.3) and~(10.47.5)]{NISTHandbook2010}, we have
\begin{align}\label{connection formu: j-J and h-H}
j_l(z)=\sqrt{\frac{\pi}{2z}}J_{l+\frac12}(z),\qquad
h_l(z)=\sqrt{\frac{\pi}{2z}}H_{l+\frac12}^{(1)}(z).
\end{align}

\begin{lemma}
\label{lemma:power-log-derivative-bounds}
For $z\in \mathbb{C}^+\!=\!\{z\in\mathbb{C}\!:\! \Im z\!>\!0\}$, we have $j_l(z)\!\neq\!0$, $h_l(z)\!\neq0$.  Define
\begin{equation}\label{power-sector-log-derivatives}
p_l(z):=1+\frac{zj_l'(z)}{j_l(z)},\qquad
q_l(z):=1+\frac{zh_l'(z)}{h_l(z)}.
\end{equation}
Writing $z=xe^{\mathbf{i}\theta}$ with $x>0$ and
$0<\theta<\pi$, we have $p_l(z)\neq 0$ and moreover
\begin{align}
\sin\theta\max\{l+1,x\}\leq|p_l(z)|&\leq  l+1+\frac{x}{\sin\theta},
\label{power-sector-p-lower}\\
|q_l(z)|&\leq x+l.
\label{power-sector-q-upper}
\end{align}
\end{lemma}
\begin{proof}
For $\nu\geq0$, $J_\nu$ and $H_\nu^{(1)}$
have no zeros in $\mathbb{C}^+$; see
\cite[Sections~10.21(i) and~10.42]{NISTHandbook2010}.
Thus, \eqref{connection formu: j-J and h-H} implies that
$j_l(z)$ and $h_l(z)$ are nonzero in $\mathbb C^+$.

\smallskip\noindent\textit{(i) Lower bound for $p_l$.} Denote $v(t)\!:=\!t j_l(zt)/j_l(z)$. We have $\mathrm{d}v/\mathrm{d}t|_{t=1}\!\!=\!p_l(z)$ and
\begin{align}\label{minimal functional}
-&\frac{\mathrm{d}^2v}{\mathrm{d}t^2}
-\left(z^2-\frac{l(l+1)}{t^2}\right)v=0,\quad 
v(0)=0,\quad v(1)=1.
\end{align}
Since $j_l$ is an entire function, it follows that $v\in C^{\infty}([0, 1])$ and $\mathrm{d}v/\mathrm{d}t$ is bounded on $[0,1]$. Multiplication by $\overline v$ and integration by parts yield
\begin{equation}\label{power-sector-energy-identity}
p_l(z)=\int_0^1\left(\left|\frac{\mathrm{d}v}{\mathrm{d}t}\right|^2
+\frac{l(l+1)}{t^2}|v|^2\right)\,\mathrm{d}t-z^2\int_0^1|v|^2\,\mathrm{d}t=:\mathcal{Q}[v]-z^2U.
\end{equation}
It follows from \eqref{power-sector-energy-identity} that
\begin{align} \label{low bound of pl 0}
|p_l(z)|\geq |\Im(e^{-\mathbf{i}\theta}p_l(z))|=\sin\theta(\mathcal{Q}[v]+x^2U).
\end{align}
By Young's inequality and
$v(0)=0, v(1)=1$, we have
\begin{align}\label{low bound of pl 1}
\mathcal{Q}[v]+x^2U\geq \int_0^1\left|\frac{\mathrm{d}v}{\mathrm{d}t}\right|^2
\,\mathrm{d}t +x^2\int_0^1|v|^2\,\mathrm{d}t\geq 2x\left|\int_0^1 \frac{\mathrm{d}v}{\mathrm{d}t}v\,\mathrm{d}t\right|= x.
\end{align}
Since $w(t)=t^{l+1}$ satisfy \eqref{minimal functional} with $z=0$,
 we deduce by integration by parts that
\begin{align}\label{low bound of pl 2}
\mathcal{Q}[v]=\mathcal{Q}[v-w]+\mathcal{Q}[w]\geq\mathcal{Q}[w]=l+1.
\end{align}
Combining \eqref{low bound of pl 0}-\eqref{low bound of pl 2} gives the lower bound of \eqref{power-sector-p-lower}.

\smallskip\noindent\textit{(ii) Upper bound for $p_l$.}
Let $a_{\nu,n}$ be the positive zeros
of $J_\nu$.  From the Mittag--Leffler expansion
\cite[Section~15.41, Eq.~(1), p.~498]{MR1349110} and using the recurrence relation
$
zJ_\nu'(z)=\nu J_\nu(z)-zJ_{\nu+1}(z),
$
we have
\begin{align}\label{Mittag--Leffler expansion}
\sum_{n=1}^{\infty}\frac{2z}{a_{\nu,n}^{2}-z^{2}}=\frac{J_{\nu+1}(z)}{J_\nu(z)}
=\frac{\nu}{z}-\frac{J_\nu'(z)}{J_\nu(z)}
\end{align}
valid for $z\neq 0$ and $\nu>-1$. Let $\nu=l+1/2$.  We deduce from  \eqref{connection formu: j-J and h-H} that 
\begin{equation}\label{power-sector-J-log-product}
p_l(z)
=l+1-\sum_{n=1}^{\infty}
\frac{2z^2}{a_{\nu,n}^{2}-z^{2}}.
\end{equation}
For every $a>0$, a direct calculation gives
\begin{equation}\label{power-sector-quadratic-distance}
|a^2-z^2|^2
=(a^2+x^2)^2\sin^2\theta+(a^2-x^2)^2\cos^2\theta\geq (a^2+x^2)^2\sin^2\theta.
\end{equation}
 Using   
$J_\nu(\mathbf{i}x)=e^{\nu\pi\mathbf{i}/2}I_\nu(x)$ in \eqref{Mittag--Leffler expansion} and applying \cite[Lemma~1, Eq.~(21)]{Paltsev1999}, we have
\begin{equation}\label{power-sector-I-sum}
\sum_{n=1}^\infty\frac{2x^2}{a_{\nu,n}^2+x^2}
=\frac{xI_\nu'(x)}{I_\nu(x)}-\nu\leq \sqrt{x^2+\nu^2}-\nu\leq x.
\end{equation}
Consequently, \eqref{power-sector-J-log-product}--\eqref{power-sector-I-sum}
yield the upper bound in \eqref{power-sector-p-lower}. Indeed,
$$
|p_l(z)-(l+1)|\leq \sum_{n=1}^{\infty}\frac{2x^2}{|a_{\nu,n}^2-z^2|}\leq \frac{1}{\sin\theta}\sum_{n=1}^\infty\frac{2x^2}{a_{\nu,n}^2+x^2}\leq \frac{x}{\sin\theta}.
$$
\smallskip\noindent\textit{(iii) Upper bound for $q_l$.}
Since $
zh_l'(z)=zh_{l-1}(z)-(l+1)h_l(z)
$,  we have
\begin{align}\label{repre: ql 1}
q_l(z)=z\frac{h_{l-1}(z)}{h_l(z)}-l. 
\end{align}
From \cite[Eqs.~(10.27.3) and (10.37.1)]{NIST:DLMF}, we have $K_{-1/2}(z)=K_{1/2}(z)$ and
 $$
 |K_{\nu-1}(w)|<|K_\nu(w)|,\quad \text{for}\ \nu\geq1,\ |\arg w|\leq \frac\pi2.
 $$
 Hence, 
further using  \eqref{connection formu: j-J and h-H} and \cite[Eq.~(10.27.8)]{NISTHandbook2010}, it follows that for $z\in\mathbb{C}^+$,
\begin{align*}
\left|\frac{h_{-1}(z)}{h_0(z)}\right|=1,\quad 
\left|\frac{h_{l-1}(z)}{h_l(z)}\right|
=
\left|\frac{H_{l-1/2}^{(1)}(z)}{H_{l+1/2}^{(1)}(z)}\right|
=
\left|\frac{K_{l-1/2}(-\mathbf iz)}{K_{l+1/2}(-\mathbf iz)}\right|
<1,\qquad l\ge1
\end{align*}
Together with \eqref{repre: ql 1}, this indicates \eqref{power-sector-q-upper}.
 This completes the proof.
\end{proof}

The following lemma gives  Bessel estimates for general $z$ in a fixed sector.
\begin{lemma}\label{lemma:power-sector-reflection}
Let $l\in\mathbb{N}_0$ and $\nu=l+1/2$. Let $\vartheta\in (0,\pi/2)$ be fixed and denote
$
\mathcal{C}_\vartheta:=\{z\in \mathbb{C}\backslash\{0\}: \vartheta\leq\arg z\leq\pi/2\}.
$
 Then for any $z\in\mathcal{C}_\vartheta$, we have
\begin{gather}
\left|\frac{1+zh_l'(z)/h_l(z)}{1+zj_l'(z)/j_l(z)}\right|
\leq\frac{2}{\sin\vartheta}
,\quad \left|\frac{h_l(z)}{j_l(z)}\right|
\leq C_*\frac{1+\sin\vartheta}{(\sin\vartheta)^{3/2}}
e^{2\nu\Re\xi(z/\nu)},
\label{power-sector-scalar-ratio}
\end{gather}
where $C_*:=\pi C_B^2/\sqrt2$ and $C_B$ denotes the constant $C$
in Lemma \ref{Theorem:quadrant-Bessel-bound}. 
\end{lemma}
\begin{proof}
Write $z=xe^{\mathbf{i}\theta}$ with $x=|z|$ and
$\vartheta\leq\theta\leq\pi/2$.
Using \eqref{power-sector-p-lower} and \eqref{power-sector-q-upper},
\begin{equation}\label{power-sector-log-ratio}
\left|\frac{q_l(z)}{p_l(z)}\right|=\left|\frac{1+zh_l'(z)/h_l(z)}{1+zj_l'(z)/j_l(z)}\right|
\leq\frac{x+l}{\sin\theta\max\{l+1,x\}}
\leq\frac{2}{\sin\vartheta},
\end{equation}
where $p_l$ and $q_l$ are defined as in Lemma~\ref{lemma:power-log-derivative-bounds}.
And moreover,
\begin{equation}\label{power-sector-log-difference}
|q_l(z)-p_l(z)|
\leq 2l+1+x+\frac{x}{\sin\theta}
\leq(1+\frac1{\sin\theta})(\nu+x).
\end{equation}
Finally, the Wronskian identity
\cite[Eq.~(10.50.1)]{NISTHandbook2010} and
\eqref{power-sector-log-derivatives} imply
\begin{equation}\label{power-sector-Wronskian-ratio}
\frac{h_l(z)}{j_l(z)}=-\mathbf{i}zh_l^2(z)(q_l(z)-p_l(z))
\overset{\eqref{connection formu: j-J and h-H}}{=}\frac\pi{2\mathbf{i}}\bigl(q_l(z)-p_l(z)\bigr)
\bigl(H_\nu^{(1)}(z)\bigr)^2.
\end{equation}
Applying \eqref{routeB-H} at $z/\nu$, we have
$
|H_\nu^{(1)}(z)|^2
\leq C_B^2|\nu^2-z^2|^{-1/2}e^{2\nu\Re\xi(z/\nu)}.
$
Taking $a=\nu$ in \eqref{power-sector-quadratic-distance} and using
$\nu+x\leq\sqrt{2(\nu^2+x^2)}$, we deduce from
\eqref{power-sector-log-difference}-\eqref{power-sector-Wronskian-ratio} that
\begin{align*}
\left|\frac{h_l(z)}{j_l(z)}\right|
\leq\frac{\pi C_B^2}{2}
\frac{(1+\sin\theta)(\nu+x)}{\sin\theta|\nu^2-z^2|^{1/2}}
e^{2\nu\Re\xi(z/\nu)}\leq\frac{\pi C_B^2}{\sqrt2}
\frac{1+\sin\theta}{(\sin\theta)^{3/2}}
e^{2\nu\Re\xi(z/\nu)}.
\end{align*}
Since $(1+s)s^{-3/2}$ is decreasing for $s>0$ and
$\sin\theta\geq\sin\vartheta$, this proves
\eqref{power-sector-scalar-ratio}.
\end{proof}

\section{Stability of the PML problems}\label{sec:stability} In this section, we shall prove Theorems \ref{thm:Helmholtz-stability} and \ref{thm:Maxwell-stability} by applying the (vector) spherical harmonic expansions and the Bessel estimates established in the previous section. 
Throughout the remaining sections in this paper,  denote $\hat{z}=\kappa \tilde{\hat{R}}$, and let $\vartheta$ be fixed  such that
$0<\vartheta\leq\arg(\tilde{\hat R})<\pi/2.$

\subsection{The Helmholtz PML problem}\label{subsec:The Helmholtz PML problem}
From \cite[Section~9.3.1]{MR2059447}, the spherical harmonics $Y_l^m(\theta,\phi)$ form a complete orthonormal basis of
$L^2(\partial B_1)$ and satisfy
\[
\Delta_{\mathbb S^2}Y_l^m+l(l+1)Y_l^m=0,\quad l\in\mathbb N_0, m\in  \mathbb{Z}\cap[-l,l]
\]
where $\Delta_{\mathbb S^2}$ is the Laplace--Beltrami operator. Thus, 
we can expand $\hat u$ and $f$ as
\begin{equation}\label{power-scalar-expansion}
\begin{aligned}
\hat u=\sum_{l=0}^\infty\sum_{m=-l}^l \hat u_{lm}(r)Y_l^m(\theta,\phi),\quad
f=\sum_{l=0}^\infty\sum_{m=-l}^l f_{lm}(r)Y_l^m(\theta,\phi).
\end{aligned}
\end{equation}
Write $X:=L^2((0,\hat R);r^2\,\mathrm{d}r)$  with
$\|v\|_X^2=\int_0^{\hat R}|v(r)|^2r^2\,\mathrm{d}r$. Parseval's identity yields
\begin{equation}\label{power-scalar-Parseval}
\begin{aligned}
\|\hat u\|_{L^2(\mathcal{D})}^2
=\sum_{l=0}^\infty\sum_{m=-l}^l
\|\hat u_{lm}\|_X^2,\quad
\|f\|_{L^2(\mathcal{D})}^2
=\sum_{l=0}^\infty\sum_{m=-l}^l
\|f_{lm}\|_X^2.
\end{aligned}
\end{equation}
Following  \cite[Section 2.2.3]{MR3899165}, the coefficients $\hat{u}_{lm}$ satisfy 
\begin{subequations}\label{power-Helmholtz-radial}
\begin{align}
&\widetilde{\mathcal L}_l\hat u_{lm}=f_{lm}\quad\text{in }(0,\hat R),
\qquad \hat u_{lm}(\hat R)=0;
\\
&\hat{u}_{lm}(0)=0\ \text{for}\ 0\neq l\in\mathbb{N}_0,\quad \text{and}\ \lim_{r\to0}r^{\frac12}\frac{\mathrm{d}\hat{u}_{00}}{\mathrm{d} r}(r)=0.
\end{align}
\end{subequations}
where 
\begin{equation}\label{power-radial-operator}
\widetilde{\mathcal L}_lv
:=-\frac1{r^2}\frac{\mathrm{d}}{\mathrm{d}r}
\left(\frac{\beta^2r^2}{\alpha}
\frac{\mathrm{d}v}{\mathrm{d}r}\right)
+\left(\frac{\alpha l(l+1)}{r^2}-\kappa^2J\right)v,\quad l\in\mathbb{N}_0.
\end{equation}
We remark that
 the homogeneous equation $\widetilde{\mathcal L}_l v=0$ has two linearly independent solutions $j_l(\kappa \tilde{r})$ and $h_l(\kappa \tilde{r})$. For any $\varphi\in X$, define the volume potential
\begin{align}\label{power-Green-potential}
(\mathcal{N}_l\varphi)(r)
:=\mathbf{i}\kappa j_l(\kappa\tilde r)
\int_r^{\hat R}h_l(\kappa\tilde t)\varphi(t)t^2\,\mathrm{d}t+\mathbf{i}\kappa h_l(\kappa\tilde r)
\int_0^rj_l(\kappa\tilde t)\varphi(t)t^2\,\mathrm{d}t.
\end{align}
Using the Wronskian 
$
j_l(\kappa\tilde r)\frac{\mathrm{d}}{\mathrm{d}r}h_l(\kappa\tilde r)
-h_l(\kappa\tilde r)\frac{\mathrm{d}}{\mathrm{d}r}j_l(\kappa\tilde r)
=\frac{\mathbf{i}\alpha}{\kappa\beta^2r^2},
$
it follows that $\mathcal{N}_l\varphi$ is a particular solution of 
$\widetilde{\mathcal L}_l v=\varphi$. 
And thus solving \eqref{power-Helmholtz-radial} leads to
\begin{equation}\label{power-Helmholtz-representation}
\hat u_{lm}(r)
=(\mathcal{N}_l f_{lm})(r)
+(\mathcal R_l f_{lm})j_l(\kappa\tilde r);
\end{equation}
where $\mathcal R_l f_{lm}$ is a constant  determined by
\begin{equation}\label{power-reflection-functional}
\mathcal R_l\varphi
:=-\mathbf{i}\kappa\frac{h_l(\hat{z})}{j_l(\hat{z})}
\int_0^{\hat R}j_l(\kappa\tilde t)\varphi(t)t^2\,\mathrm{d}t,\quad \forall\ \varphi\in X,
\end{equation}
see also \cite[Eqs.~(2.30)--(2.31)]{MR3899165}. Following Lemma \ref{lemma:power-log-derivative-bounds}, we have $j_l(\hat{z})\neq 0$.  

To analyze \eqref{power-Helmholtz-representation}, we need to estimate $j_l(\kappa\tilde{r})$ and  $h_l(\kappa\tilde{r})$. Denote
\begin{equation}\label{power-envelope}
b_\nu(r):=(\kappa|\tilde r|)^{-1/2}
|\nu^2-\kappa^2\tilde r^2|^{-1/4},\quad \eta_\nu(r):=-\nu\Re\xi(\kappa\tilde r/\nu).
\end{equation}
For $\nu=l+1/2$ with $l\in\mathbb N_0$, applying Lemma~\ref{Theorem:quadrant-Bessel-bound} and  \eqref{connection formu: j-J and h-H} yields
\begin{equation}\label{power-Bessel-envelope-input}
|j_l(\kappa\tilde r)|\leq C b_\nu(r)e^{\eta_\nu(r)},\qquad
|h_l(\kappa\tilde r)|\leq C b_\nu(r)e^{-\eta_\nu(r)},
\end{equation}
hold for $0<r\leq\hat R$, except at a possible point $\nu=\kappa\tilde{r}$. 
 
 The next lemma gives several properties of $\eta_\nu$  used in the subsequent analysis.
\begin{lemma}\label{lemma:power-phase-properties}
Let $\eta_\nu$ be defined in \eqref{power-envelope}.
Then the following properties hold.
\begin{enumerate}
\item[(i)] 
The function $\eta_\nu$ is nondecreasing in $r$ on $(0,\hat R]$.
\item[(ii)] 
For every $\nu>0$, there holds
\begin{align}
\eta_\nu(\hat R)-\eta_\nu(r)\geq{\kappa\sin\vartheta}[\hat{S}-S(r)]/2,\quad 0<r\leq \hat{R}.
\end{align}
\end{enumerate}
\end{lemma}
\begin{proof}
(i) For $z\in\mathbb C_{++}$, it follows from \eqref{power-phase} that
$\xi'(z)=-\sqrt{1-z^2}/z$. 
Since
$$
2\Re\xi'(z)\Im\xi'(z)
=\Im\bigl((\xi'(z))^2\bigr)
=-2\Re z\,\Im z/|z|^4<0,
$$
the branch convention
\eqref{power-square-root-convention} then implies that
$
\Im\xi'(z)>0, \Re\xi'(z)<0 
$
for $z\in\mathbb{C}_{++}$. 
By the continuity of $\xi'$ on
$\overline{\mathbb C_{++}}\setminus\{0\}$ and using $\mathrm{d}\tilde r/\mathrm{d}r=\alpha$, we deduce that
\begin{equation}\label{power-phase-monotonicity}
\eta_\nu'(r)=\kappa\left[-\Re\xi'(\kappa\tilde r/\nu)
+\sigma(r)\Im\xi'(\kappa\tilde r/\nu)\right]\geq0,\quad \text{a.e.}\ \ r\in(0,\hat{R}].
\end{equation}
Since $\sigma\in L^\infty(0,\hat R)$ and $\xi\in C^1(0,+\infty)$, $\eta_\nu$ is locally
Lipschitz continuous and thus  locally absolutely continuous on $(0,\hat{R}]$. Therefore \eqref{power-phase-monotonicity} indicates (i).
\par\smallskip
\noindent(ii) 
From the  Newton-Leibniz formula and \eqref{power-phase-monotonicity}, we have
\begin{equation}\label{lower bound of eta:hatR-r}
\eta_\nu(\hat R)-\eta_\nu(r)=\int_r^{\hat{R}}\eta_\nu'(r)\mathrm{d} r\geq \kappa\int_r^{\hat{R}}\sigma(r)\Im \xi'(\kappa\tilde{r}/\nu)\mathrm{d}r.
\end{equation}
 We now derive a lower bound for $\Im \xi'(z)$. For $z\in \overline{\mathbb C_{++}}\setminus\{0\}$, we have $(\xi'(z))^2=z^{-2}-1$. Hence,  the identity $2(\Im w)^2=|w^2|-\Re(w^2)$, $w\in\mathbb{C}$ implies that
\begin{align*}
2(\Im\xi'(z))^2=\frac{|1-z^2|}{|z|^2}+1-\frac{\Re(z^2)}{|z|^4}\geq
\frac{(1+|z|^2)(|z|^2-\Re(z^2))}{|z|^4}=\frac{2(1+|z|^2)(\Im z)^2}{|z|^4},
\end{align*}
Since $\Im\xi'(z)>0$ in $\mathbb{C}_{++}$, using the continuity of $\xi'$, the above inequality implies that for $z\in\overline{\mathbb C_{++}}\setminus\{0\}$, there holds $\Im\xi'(z)\geq
\Im z/|z|$.
Hence, by \eqref{lower bound of eta:hatR-r}, we have
\begin{align*}
\eta_\nu(\hat R)-\eta_\nu(r)&\geq \frac{\kappa}{|\tilde{\hat{R}}|}\int_r^{\hat{R}}\sigma(r)S(r)\mathrm{d} r=\frac{\kappa[S^2(\hat{R})-S^2(r)]}{2\lvert\tilde{\hat{R}}\rvert}
\geq\frac{\kappa \hat{S}[\hat{S}-S(r)]}{2\lvert\tilde{\hat{R}}\rvert}\\
&\geq {\kappa\sin\vartheta}[\hat{S}-S(r)]/2.
\end{align*}
This completes the proof.
\end{proof}
\begin{lemma}\label{lemma:power-Green}
Let  $\mathcal{N}_l\varphi$ be defined as in \eqref{power-Green-potential} . Then for every $l\in\mathbb{N}_0$ and $\varphi\in X$
\begin{equation}\label{power-Green-bound}
\|\mathcal{N}_l\varphi\|_X\lesssim\kappa^{-1}\|\varphi\|_X.
\end{equation}
\end{lemma}
\begin{proof}
Let $\nu=l+\frac12$ and write \eqref{power-Green-potential}   as $\mathcal{N}_l \varphi(r)=\int_0^{\hat{R}}g_l(r,t)\varphi(t)t^2\mathrm{d}t$, where
\begin{equation}\label{power-Green-kernel}
g_l(r,t):=
\begin{cases}
\mathbf{i}\kappa j_l(\kappa\tilde r)h_l(\kappa\tilde t),&r\leq t,\\
\mathbf{i}\kappa j_l(\kappa\tilde t)h_l(\kappa\tilde r),&r>t.
\end{cases}
\end{equation}
Using \eqref{power-envelope} and  Lemma~\ref{lemma:power-phase-properties}(i), for either $r\leq t$ or $r>t$,
\begin{equation}\label{power-ordered-product}
|g_l(r,t)|\lesssim\kappa b_\nu(r)b_\nu(t)
e^{\eta_\nu(\min(r,t))-\eta_\nu(\max(r,t))}
\leq\kappa b_\nu(r)b_\nu(t),
\end{equation}
where $b_\nu$ is defined in \eqref{power-envelope}. The Cauchy-Schwarz inequality therefore yields
\begin{align}\label{power-Green-estimate}
\|\mathcal{N}_l\varphi\|_X
\leq
\left(\int_0^{\hat R}\int_0^{\hat R}r^2t^2|g_l(r,t)|^2
\,\mathrm{d}t\,\mathrm{d}r\right)^{1/2}
\|\varphi\|_X\lesssim \kappa \|b_\nu\|_X^2\|\varphi\|_X.
\end{align}
Since $\tilde r=r+\mathbf{i} S(r)$, we have
\begin{equation}\label{expan:v2-k2r2}
|\nu^2-\kappa^2\tilde r^2|^2
=(\nu^2-\kappa^2r^2)^2
+2\kappa^2S^2(r)(\nu^2+\kappa^2r^2)+\kappa^4S^4(r).
\end{equation}
Thus $|\tilde r|\geq r$ and
$|\nu^2-\kappa^2\tilde r^2|\geq|\nu^2-\kappa^2r^2|$.
With $s=\kappa r$, we obtain
\begin{equation}\label{power-envelope-integral}
\begin{aligned}
 \|b_\nu\|_X^2
&\leq\kappa^{-3}\int_0^{\kappa\hat R}
\frac{s}{|\nu^2-s^2|^{1/2}}\,\mathrm{d}s=\kappa^{-3}
\begin{cases}
\nu-\sqrt{\nu^2-\kappa^2\hat R^2},&\kappa\hat R\leq\nu\\
\nu+\sqrt{\kappa^2\hat R^2-\nu^2},&\kappa\hat R>\nu
\end{cases}
\\
&\leq2\hat R\kappa^{-2}.
\end{aligned}
\end{equation}
Substitution into \eqref{power-Green-estimate} yields \eqref{power-Green-bound}. This completes the proof.
\end{proof}
\begin{lemma}\label{lemma:power-scalar-reflection}
Let $\mathcal R_l$ be defined by \eqref{power-reflection-functional}.
Then, for every $l\in\mathbb N_0$ and $\varphi\in X$,
\begin{equation}\label{power-scalar-reflected-bound}
\|(\mathcal R_l\varphi)j_l(\kappa\tilde r)\|_X
\lesssim\kappa^{-2}\|\varphi\|_X.
\end{equation}
\end{lemma}
\begin{proof}
Applying the Cauchy-Schwarz inequality and Lemma \ref{lemma:power-sector-reflection} yields
\begin{align}\label{reflection-Rj-estimate}
|\mathcal R_l\varphi|\leq \kappa\left|\frac{h_l(\hat z)}{j_l(\hat z)}\right|
\|j_l(\kappa\tilde r)\|_X\|\varphi\|_X\lesssim \kappa e^{-2\eta_\nu(\hat{R})}\|j_l(\kappa\tilde r)\|_X\|\varphi\|_X.
\end{align}
Hence, it remains to estimate $e^{-\eta_\nu(\hat{R})}\|j_l(\kappa\tilde r)\|_X$. 
For convenience, write
$$
D_1=\{r\in (0,\hat{R}): S(r)>\hat{S}/2\},\quad D_2=\{r\in (0,\hat{R}): S(r)\leq \hat{S}/2\}.
$$
For $r\in D_1$, we have
$r>R$. Since $\sigma(r)$ is nondecreasing, we have
$$
\hat{S}-S(r)=\int_r^{\hat R}\sigma(t)\,\mathrm{d}t\geq \frac{\hat{R}-r}{\hat{R}-R}\int_R^{\hat R}\sigma(t)\,\mathrm{d}t =:\overline{\sigma}(\hat{R}-r),\qquad R\leq r\leq\hat R.
$$
Since 
$|\nu^2-\kappa^2\tilde r^2|\geq\kappa^2\Im\tilde{r}^2=2\kappa^2rS(r)\geq \kappa^2r\hat{S}$,
 Lemma~\ref{lemma:power-phase-properties}(ii) then yields
\begin{align}
r^2b^2_\nu(r)e^{-2[\eta_{\nu}(\hat{R})-\eta_\nu(r)]}
=\frac{r^2e^{-2[\eta_{\nu}(\hat{R})-\eta_\nu(r)]}}{\kappa|\tilde r|\,|\nu^2-\kappa^2\tilde r^2|^{1/2}}\lesssim \kappa ^{-2}e^{-\kappa\overline{\sigma}(\hat{R}-r)\sin\vartheta}.\label{D1 estimate}
\end{align}
Instead for $r\in D_2$,
Lemma~\ref{lemma:power-phase-properties}(ii) yields
\begin{align}\label{D2 estimate}
\eta_\nu(\hat R)-\eta_\nu(r)
\geq\frac{\kappa\sin\vartheta}{2}[\hat{S}-S(r)]
\geq\frac{\kappa \hat{S}\sin\vartheta}{4}.
\end{align}
Hence, by \eqref{D1 estimate}, \eqref{D2 estimate} and \eqref{power-envelope-integral}, we deduce from \eqref{power-envelope} that for $l\in\mathbb{N}_0$,
\begin{align}
e^{-2\eta_\nu(\hat{R})}\|j_l(\kappa\tilde{r})\|_X^2
&\lesssim \int_0^{\hat{R}} r^2|b_{\nu}(r)|^2e^{-2[\eta_{\nu}(\hat{R})-\eta_\nu(r)]}\mathrm{d} r.\notag
\\
&\lesssim \kappa^{-2}\int_{D_1}e^{-\kappa\overline{\sigma}(\hat{R}-r)\sin\vartheta}\mathrm{d} r
+e^{-\frac12\kappa \hat{S}\sin\vartheta}\int_{D_2} r^2|b_\nu(r)|^2\mathrm{d} r\notag
\\
&\lesssim \kappa^{-2}\int_0^{\hat{R}}e^{-\kappa\overline{\sigma}r\sin\vartheta}\mathrm{d} r
+e^{-\frac12\kappa \hat{S}\sin\vartheta}\|b_\nu\|_X^2
\lesssim\kappa^{-3}.\label{power-endpoint-j}
\end{align}
Together with \eqref{reflection-Rj-estimate}, this indicates \eqref{power-scalar-reflected-bound}. This completes the proof.
\end{proof}

Applying Lemmas~\ref{lemma:power-Green}
and~\ref{lemma:power-scalar-reflection} to
\eqref{power-Helmholtz-representation}, we obtain
\begin{equation}\label{power-scalar-modal-bound}
\|\hat u_{lm}\|_X
\lesssim\kappa^{-1}\|f_{lm}\|_X,\quad \forall\ l\in\mathbb{N}_0, m\in\mathbb{Z}\cap [-l, l].
\end{equation}
Summing \eqref{power-scalar-modal-bound} and using
Parseval's identity \eqref{power-scalar-Parseval}, we obtain
\[
\|\hat u\|_{L^2(\mathcal D)}^2
=\sum_{l=0}^\infty\sum_{m=-l}^l\|\hat u_{lm}\|_X^2
\lesssim\kappa^{-2}\|f\|_{L^2(\mathcal D)}^2.
\]
Taking $v=\hat u$ in \eqref{variational formulation of Helmholtz-PML} and using \eqref{eqAA-1L2} proves Theorem \ref{thm:Helmholtz-stability}. Indeed
\begin{align*}
\|\nabla\hat u\|_{\bm L^2(\mathcal D)}^2
\lesssim\|f\|_{L^2(\mathcal D)}\|\hat u\|_{L^2(\mathcal D)}
+\kappa^2\|\hat u\|_{L^2(\mathcal D)}^2\lesssim\|f\|_{L^2(\mathcal D)}^2.
\end{align*}

\subsection{The Maxwell PML problem}
Let $\hat{\bm E}_0$ solve \eqref{eq:maxwell} with 
$\bm f_0\in\bm H(\mathbf{div}^0,\mathcal D)$.
We first introduce the vector spherical harmonics (VSH) by
\begin{align}\label{power-VSH-basis}
\bm{Y}_{lm}=Y_l^m \hat{\bm{x}},\quad l\geq0;\quad 
\bm{U}_{lm}=\frac1{\sqrt{l(l+1)}}\nabla_{\mathbb{S}^2}Y_l^m;\quad
\bm{V}_{lm}=\bm{U}_{lm}\times \hat{\bm{x}},\quad l\geq1,
\end{align}
where $\nabla_{\mathbb S^2}$ denotes
the surface gradient. 
The VSH defined in \eqref{power-VSH-basis} form a complete orthonormal
basis of $\bm L^2(\partial B_1)$; see
\cite[Theorem~9.11 and Lemma~9.15]{MR2059447}. 

Therefore, for any $\bm w\in\bm L^2(\mathcal{D})$, we have the VSH expansions
$$
\bm{w}(\bm{x})\!=\!w_{00}^{(1)}(r)\bm{Y}_{00}(\hat{\bm{x}})+\sum_{l=1}^{+\infty}\sum_{m=-l}^{l}\left(w_{lm}^{(1)}(r)\bm{Y}_{lm}(\hat{\bm{x}})+w_{lm}^{(2)}(r)\bm{U}_{lm}(\hat{\bm{x}})+w_{lm}^{(3)}(r)\bm{V}_{lm}(\hat{\bm{x}})\right). 
$$
The orthonormality of the VSH gives
\begin{align}\label{Parseval identity}
\|\bm w\|_{\bm L^2(\mathcal{D})}^2
=\|w_{00}^{(1)}\|_X^2
+\sum_{l=1}^{+\infty}\sum_{m=-l}^{l}\sum_{j=1}^3
\|w_{lm}^{(j)}\|_X^2.
\end{align}
By \cite[Lemmas 2.3 and 3.6]{ShiLiWu2026SphericalPML}, since $\mathbf{div}(\mathbb A^{-1}\!\hat{\bm E}_0)\!=\!0$ and $\mathbf{div}\bm f_0\!=\!0$, the VSH coefficients with respect to $\bm{Y}_{00}$ of $\hat{\bm E}_0$ and $\bm f_0$  vanish.  And thus
 we can expand $\hat{\bm E}_0$ and $\bm f_0$ as
\begin{equation}\label{power-VSH-expansions}
\begin{aligned}
\hat{\bm E}_0
&=\sum_{l=1}^\infty\sum_{m=-l}^l
\left(\alpha\hat E_{lm}^{(1)}(r)\bm Y_{lm}
+\beta\hat E_{lm}^{(2)}(r)\bm U_{lm}
+\beta\hat E_{lm}^{(3)}(r)\bm V_{lm}\right),\\
\bm f_0
&=\sum_{l=1}^\infty\sum_{m=-l}^l
\left(f_{lm}^{(1)}(r)\bm Y_{lm}
+f_{lm}^{(2)}(r)\bm U_{lm}+f_{lm}^{(3)}(r)\bm V_{lm}\right).
\end{aligned}
\end{equation}
The divergence-free conditions also imply
\begin{equation}\label{power-modal-divergence}
\begin{aligned}
\frac{\mathrm{d}}{\mathrm{d}r}
\left(\beta^2r^2\hat E_{lm}^{(1)}\right)
=\sqrt{l(l+1)}\,\alpha\beta r\hat E_{lm}^{(2)},\quad 
\frac{\mathrm{d}}{\mathrm{d}r}\left(r^2 f_{lm}^{(1)}\right)
=\sqrt{l(l+1)}\,r f_{lm}^{(2)}.
\end{aligned}
\end{equation}
To proceed, 
set $\hat f_{lm}^{(1)}:=\alpha f_{lm}^{(1)}$ and
$\hat f_{lm}^{(j)}:=\beta f_{lm}^{(j)}$ for $j=2,3$, 
and denote
\begin{equation}\label{power-shifted-coefficients}
\begin{aligned}
 \hat E_{lm}^-&\!:=\!
 \sqrt{\frac{l}{2l+1}}\,\hat E_{lm}^{(1)}
 \!+\!\sqrt{\frac{l+1}{2l+1}}\,\hat E_{lm}^{(2)},
 &
 \hat E_{lm}^+&\!:=\!
 \sqrt{\frac{l+1}{2l+1}}\,\hat E_{lm}^{(1)}
 -\sqrt{\frac{l}{2l+1}}\,\hat E_{lm}^{(2)},\\
 \hat f_{lm}^-&\!:=\!
 \sqrt{\frac{l}{2l+1}}\,\hat f_{lm}^{(1)}
 \!+\!\sqrt{\frac{l+1}{2l+1}}\,\hat f_{lm}^{(2)},
 &
 \hat f_{lm}^+&:=
 \sqrt{\frac{l+1}{2l+1}}\,\hat f_{lm}^{(1)}
 -\sqrt{\frac{l}{2l+1}}\,\hat f_{lm}^{(2)}.
\end{aligned}
\end{equation}
A direct calculation implies
\begin{align} \label{eq:norm-identity}
 |\hat E_{lm}^{(1)}|^2+|\hat E_{lm}^{(2)}|^2
 =|\hat E_{lm}^-|^2+|\hat E_{lm}^+|^2
,\quad
 |\hat f_{lm}^{(1)}|^2+|\hat f_{lm}^{(2)}|^2
 =|\hat f_{lm}^-|^2+|\hat f_{lm}^+|^2.
\end{align}
Following \cite[Lemmas~3.7 and~4.2]{ShiLiWu2026SphericalPML},
the coefficients $\hat{E}_{lm}^{\pm}$ and $\hat{E}_{lm}^{(3)}$, $l\geq1$ satisfy 
\begin{equation}\label{power-shifted-ODEs}
\widetilde{\mathcal L}_{l-1}\hat E_{lm}^-=\hat f_{lm}^-,\qquad
\widetilde{\mathcal L}_{l+1}\hat E_{lm}^+=\hat f_{lm}^+,\qquad
\widetilde{\mathcal L}_{l}\hat E_{lm}^{(3)}=\hat f_{lm}^{(3)},
\end{equation}
and the boundary conditions at $r=0, \hat{R}$,
\begin{subequations}\label{power-shifted-ODEs-bdc}
\begin{align}
\lim_{r\to0^+}r^{1/2}\hat E_{lm}^{\pm}(r)=0,\qquad
\lim_{r\to0^+}\hat E_{lm}^{(3)}(r)&=0,\label{power-Maxwell-origin}\\
\sqrt{l+1}\,\hat E_{lm}^-(\hat R)
-\sqrt l\,\hat E_{lm}^+(\hat R)=0,\quad \hat E_{lm}^{(3)}(\hat R)&=0,
\label{power-Maxwell-outer-pec}\\
\left.\frac{\mathrm{d}}{\mathrm{d}r}
\left[\tilde r^2\left(\sqrt l\,\hat E_{lm}^-
+\sqrt{l+1}\,\hat E_{lm}^+\right)\right]\right|_{r=\hat R}&=0.
\label{power-Maxwell-outer-div}
\end{align}
\end{subequations}
We remark that the conditions \eqref{power-Maxwell-outer-pec} and \eqref{power-Maxwell-outer-div}  follow from $\hat{\bm{E}}_0\times\hat{\bm{x}}=\bm{0}$ and the divergence-free condition \eqref{power-modal-divergence}, respectively. Solving
\eqref{power-shifted-ODEs}-\eqref{power-shifted-ODEs-bdc}  leads to
\begin{align}
\hat E_{lm}^{(3)}(r)
=(\mathcal{N}_l\hat f_{lm}^{(3)})(r)
+(\mathcal R_l\hat f_{lm}^{(3)})j_l(\kappa\tilde r),\label{power-TE-representation}
\end{align}
which has the same form as \eqref{power-Helmholtz-representation}.  
And 
\begin{subequations}\label{eq:exact-shifted-representations}
\begin{align}
\hat E_{lm}^-(r)
&=(\mathcal N_{l-1}\hat f_{lm}^-)(r)
+\sqrt{\frac{l+1}{2l+1}}
(\mathcal R_l^-\hat f_{lm}^{(1)})j_{l-1}(\kappa\tilde r),
\label{eq:exact-shifted-representation-minus}\\
\hat E_{lm}^+(r)
&=(\mathcal N_{l+1}\hat f_{lm}^+)(r)
+\sqrt{\frac{l}{2l+1}}
(\mathcal R_l^+\hat f_{lm}^{(1)})j_{l+1}(\kappa\tilde r),
\label{eq:exact-shifted-representation-plus}
\end{align}
\end{subequations}
Set  
$F_{lm}(r):=r^2f_{lm}^{(1)}(r)$. The constant $\mathcal R_l^{\pm} \hat{f}^{(1)}_{lm}$ is determined by
\begin{align}\label{power-shifted-reflection}
\mathcal R_l^\pm\hat f_{lm}^{(1)}
:=\frac{\kappa\hat C_{lm}}{\sqrt{l(l+1)}}
\pm\frac{\mathbf{i}\kappa\tilde{\hat R}F_{lm}(\hat R)}
{\sqrt{l(l+1)}}h_{l\pm1}(\hat z),
\end{align}
where $F_{lm}(\hat R)$ is well-defined since $F_{lm}\in H^1(0,\hat R)\hookrightarrow C([0,\hat{R}])$ by  \eqref{power-modal-divergence}; and 
\begin{equation}\label{power-C1}
\hat C_{lm}
:=\frac{1+\hat{z}\,h_l'(\hat{z})/h_l(\hat{z})}{1+\hat{z}\,j_l'(\hat{z})/j_l(\hat{z})}
\,\mathcal R_l\!\left(\tilde r\hat f_{lm}^{(1)}\right).
\end{equation}
Following Lemma \ref{lemma:power-log-derivative-bounds}, we have $1+\hat{z}\,j_l'(\hat{z})/j_l(\hat{z})\neq 0$.

 To proceed, we need an additional estimate for $\eta_\nu$ with respect to the order $\nu$.
\begin{lemma}\label{lemma:power-phase-order}
Let $\eta_\nu$ be defined in \eqref{power-envelope}. Then  for fixed $r\in (0,\hat{R}]$, the function $\eta_\nu(r)$ is nonincreasing in $\nu>0$. Moreover, for $\nu=l+1/2$ with $l\in\mathbb N$, we have
\begin{align}
e^{\eta_{\nu\pm 1}(r)-\eta_\nu(r)}
\leq\frac{l+\sqrt{l^2+\kappa^2|\tilde r|^2}}{\kappa|\tilde r|}
\leq1+\frac{2l}{\kappa|\tilde r|}.
\label{power-adjacent-phase}
\end{align}
\end{lemma}
\begin{proof}
For fixed $r\in(0,\hat R]$, write
$\tilde{\eta}(\nu):=\eta_\nu(r)$ with 
$\nu>0$. Using \eqref{power-phase},  we have
\begin{align}\label{deta_drho}
\frac{\mathrm{d} \tilde{\eta}}{\mathrm{d}\nu}
=-\ln\left|
\frac{\nu+\sqrt{\nu^2-\kappa^2\tilde r^2}}{\kappa\tilde r}
\right|.
\end{align}
By the branch convention \eqref{power-square-root-convention},
$\Re\sqrt{\nu^2-\kappa^2\tilde r^2}\geq0$, and hence
\begin{align}\label{lowerbd-log v+w}
\left|\nu+\sqrt{\nu^2-\kappa^2\tilde r^2}\right|^2
\geq\nu^2+|\nu^2-\kappa^2\tilde r^2|
\geq\kappa^2|\tilde r|^2.
\end{align}
Thus $\tilde{\eta}$ is nonincreasing for $\nu>0$.
Together with the triangle inequality, this yields
\begin{align}\label{endpoint estimate: nu+1-nu-1}
\eta_{\nu-1}(r)-\eta_\nu(r)\leq\int_{\nu-1}^{\nu}
\ln\frac{\rho+\sqrt{\rho^2+\kappa^2|\tilde r|^2}}
{\kappa|\tilde r|}\,\mathrm{d}\rho
\leq\ln\frac{l+\sqrt{l^2+\kappa^2|\tilde r|^2}}
{\kappa|\tilde r|},
\end{align}
where the last inequality follows from Jensen's inequality
and the concavity of
$\ln(\rho+\sqrt{\rho^2+\kappa^2|\tilde r|^2})$ in $\rho>0$.
This completes the proof.
\end{proof}
\begin{lemma}\label{lemma:power-coupled-reflection}
Let $\mathcal{R}_l^{\pm}\hat f_{lm}^{(1)}$ be defined as in \eqref{power-shifted-reflection}. Then for every $l\in\mathbb{N}$, we have
\begin{equation}\label{power-coupled-reflected-bound}
\begin{aligned}
\|(\mathcal R_l^\pm\hat f_{lm}^{(1)})j_{l\pm1}(\kappa\tilde r)\|_X
\lesssim\kappa^{-1}
\left(\|\hat f_{lm}^{(1)}\|_X+\|\hat f_{lm}^{(2)}\|_X\right).
\end{aligned}
\end{equation}
\end{lemma}
\begin{proof}
Let $\nu=l+1/2$. From the definition of $\mathcal{R}_l^{\pm}$, we have
\begin{align}\label{bound-Rpm-f}
|\mathcal{R}_l^{\pm}\hat f_{lm}^{(1)}|
\leq \frac{\kappa}{\sqrt{l(l+1)}}\left(|\hat{C}_{lm}|+|\tilde{\hat R}||F_{lm}(\hat R)||h_{l\pm1}(\hat z)|\right).
\end{align}
Applying Lemma \ref{lemma:power-sector-reflection} to \eqref{power-C1}, and using  \eqref{reflection-Rj-estimate} and \eqref{power-endpoint-j}, we have
$$
|\hat{C}_{lm}|\leq \frac{2}{\sin\vartheta}\left|\mathcal R_l\!\left(\tilde r\hat f_{lm}^{(1)}\right)\right|\lesssim \kappa e^{-2\eta_\nu(\hat{R})}\|j_l(\kappa\tilde r)\|_X\|\tilde{r}\hat{f}_{lm}^{(1)}\|_X.
$$
Since $|\tilde{r}|\leq |\tilde{\hat{R}}|\lesssim 1$ and $l\geq 1$, by \eqref{power-endpoint-j} and Lemma \ref{lemma:power-phase-order}, we have
\begin{align}\label{power-low-C-reflection}
\frac{\kappa}{\sqrt{l(l+1)}}
\|\hat C_{lm}j_{l\pm1}(\kappa\tilde r)\|_X
\lesssim\frac{\kappa^{-1}}{\sqrt{l(l+1)}}
e^{\eta_{\nu\pm1}(\hat R)-\eta_\nu(\hat R)}
\|\hat f_{lm}^{(1)}\|_X\lesssim\kappa^{-1}
\|\hat f_{lm}^{(1)}\|_X.
\end{align}
%
%
We next estimate the terms containing $F_{lm}(\hat R)$.
Since $\hat{f}^{(2)}_{lm}\!=\!\beta f^{(2)}_{lm}$,  using \eqref{power-modal-divergence},
\begin{equation}\label{power-source-divergence}
F_{lm}'(r)
=\sqrt{l(l+1)}\,\beta^{-1}r\hat f_{lm}^{(2)},
\qquad F_{lm}(0)=0,
\end{equation}
where the endpoint condition follows from $F_{lm}\in H^1(0,\hat R)$ and
$F_{lm}/r\in L^2(0,\hat R)$.

Since $|\beta|\geq1$, integrating \eqref{power-source-divergence} over $(0, \hat{R})$ and applying H\"{o}lder's inequality yield%
\begin{equation}\label{power-source-trace}
\frac{|\tilde{\hat R}F_{lm}(\hat R)|}{\sqrt{l(l+1)}}=\frac{|\tilde{\hat{R}}|}{\sqrt{l(l+1)}}\left|\int_0^{\hat{R}}F_{lm}'(r)\mathrm{d}r\right|
\leq|\tilde{\hat R}|\int_0^{\hat{R}}\left|r\hat f_{lm}^{(2)}\right|\mathrm{d}r
\lesssim\|\hat f_{lm}^{(2)}\|_X.
\end{equation}
Since  $\hat{z}=\kappa\tilde{\hat{R}}$ and 
$
|(\nu\pm1)^2-\hat{z}^2|\geq\Im (\hat{z}^2)=2\Re{\hat{z}}\Im{\hat{z}}
=2\kappa^2\hat R \hat{S},
$
it follows that $b_{\nu\pm1}(\hat{R})\lesssim \kappa^{-1}$. And then we deduce from \eqref{power-Bessel-envelope-input},  \eqref{power-endpoint-j} and \eqref{power-source-trace} that
\begin{equation}\label{power-low-trace-reflection}
\frac{\kappa|\tilde{\hat R}F_{lm}(\hat R)|}{\sqrt{l(l+1)}}
|h_{l\pm1}(\hat z)|\|j_{l\pm1}(\kappa\tilde r)\|_X
\lesssim\kappa^{-3/2}\|\hat f_{lm}^{(2)}\|_X.
\end{equation}
Together with \eqref{bound-Rpm-f} and \eqref{power-low-C-reflection}, this  yields
\eqref{power-coupled-reflected-bound}. This completes the proof.
\end{proof}

Now, we are ready to prove Theorem \ref{thm:Maxwell-stability}. For $\bm f\in\bm L^2(\mathcal D)$, let $p_0\in H_0^1(\mathcal D)$ solve
\[
(\mathbb A^{-1}\nabla p_0,\nabla q)=(\bm f,\nabla q),
\qquad\forall\,q\in H_0^1(\mathcal D).
\]
By \eqref{eqAA-1L2} and the Lax--Milgram lemma, $p_0$ is well defined,
and
\begin{equation}\label{power-source-reduction}
\bm f=\bm f_0+\mathbb A^{-1}\nabla p_0,\qquad
\mathbf{div}\bm f_0=0,\qquad
\|\bm f_0\|_{\bm L^2(\mathcal D)}
+\|\nabla p_0\|_{\bm L^2(\mathcal D)}
\lesssim\|\bm f\|_{\bm L^2(\mathcal D)}.
\end{equation}
Since $\nabla p_0\in\bm H_0(\curl,\mathcal D)$ and
$\curl \ \nabla p_0=0$, the field
$\hat{\bm E}_0:=\hat{\bm E}+\kappa^{-2}\nabla p_0$
satisfies
\begin{align*}
\curl (\mathbb A\curl \,\hat{\bm E}_0)
-\kappa^2\mathbb A^{-1}\hat{\bm E}_0
&=\bm f_0,\quad \text{in }\mathcal D,
\\
\hat{\bm E}_0\times\hat{\bm x}
&=\bm0,\quad\ \text{on }\hat\Gamma.
\end{align*}
We estimate the coefficients of $\hat{\bm{E}}_0$ in \eqref{power-VSH-expansions}.
Lemmas~\ref{lemma:power-Green}-\ref{lemma:power-scalar-reflection}
and \eqref{power-TE-representation}, imply
\begin{align}\label{power-modal-bound-maxwell 3}
\|\hat E_{lm}^{(3)}\|_X
\lesssim\kappa^{-1}\|\hat f_{lm}^{(3)}\|_X,\quad \forall\ l\in\mathbb{N}_1, m\in\mathbb{Z}\cap [-l, l].
\end{align}
Applying Lemmas~\ref{lemma:power-Green}
and~\ref{lemma:power-coupled-reflection} to
\eqref{eq:exact-shifted-representations}, and using
\eqref{eq:norm-identity} yields for $j=1,2,$
\begin{align}\label{power-modal-bound-maxwell 12}
\|\hat E_{lm}^{(j)}\|_X
\lesssim\kappa^{-1}
\left(
\|\hat f_{lm}^{(1)}\|_X+\|\hat f_{lm}^{(2)}\|_X\right),\quad \forall\ l\in\mathbb{N}_1, m\in\mathbb{Z}\cap [-l, l].
\end{align}
Summing \eqref{power-modal-bound-maxwell 3}-\eqref{power-modal-bound-maxwell 12} and 
using the orthogonality of VSH, 
we obtain
\begin{align*}
\|\hat{\bm E}_0\|_{\bm L^2(\mathcal D)}^2&\lesssim
\sum_{l=1}^\infty\sum_{m=-l}^l
\sum_{j=1}^3\|\hat E_{lm}^{(j)}\|_X^2\lesssim\kappa^{-2}\sum_{l=1}^\infty\sum_{m=-l}^l
\sum_{j=1}^3\|\hat f_{lm}^{(j)}\|_X^2
\lesssim\kappa^{-2}\|\bm f_0\|_{\bm L^2(\mathcal D)}^2.
\end{align*}
Together with \eqref{power-source-reduction}, the definition of $\hat{\bm E}_0$ implies
\begin{equation}\label{power-field-reduction}
\|\hat{\bm E}\|_{\bm L^2(\mathcal D)}
\leq\|\hat{\bm E}_0\|_{\bm L^2(\mathcal D)}
+\kappa^{-2}\|\nabla p_0\|_{\bm L^2(\mathcal D)}
\lesssim\kappa^{-1}\|\bm f\|_{\bm L^2(\mathcal D)}.
\end{equation}
Finally, testing \eqref{variational formulation of Maxwell-PML} with
$\bm v=\hat{\bm E}$ and using Lemma~\ref{lemma:power-coefficients} yields Theorem \ref{thm:Maxwell-stability}. Indeed,
\begin{align*}
\|\curl \hat{\bm E}\|_{\bm L^2(\mathcal D)}^2
\lesssim\|\bm f\|_{\bm L^2(\mathcal D)}
\|\hat{\bm E}\|_{\bm L^2(\mathcal D)}
+\kappa^2\|\hat{\bm E}\|_{\bm L^2(\mathcal D)}^2\lesssim\|\bm f\|_{\bm L^2(\mathcal D)}^2.
\end{align*}

\section{Convergence of the PML problems}\label{sec:convergence} In this section, we shall prove Theorems \ref{thm:Helmholtz-exponential-error}-\ref{thm:Maxwell-exponential-error} by using Bessel estimates as in the previous section and the following  difference estimate for $\eta_\nu$ (obtained by taking $z=\kappa \tilde{\hat{R}}/\nu$ and $\Theta=\kappa R/\nu$ in Lemma \ref{lem:phase-gap-real-endpoint}):
\begin{align}\label{phase estimate of eta}
\eta_\nu(\hat R)-\eta_\nu(R)
\geq \kappa d\quad \text{for}\ \nu>0\quad \text{where}\quad d=\hat{S}
\sqrt{1-R^2/|\tilde{\hat{R}}|^2}.
\end{align}
Remark~\ref{rem:phase-gap-equality} shows that the equality holds if and only if $\left|\frac{1+\sqrt{1-\Theta^2}}{\Theta}\right|=\left|\frac{1+\sqrt{1-z^2}}z\right|$.

\subsection{Helmholtz truncation error} \label{subsection:Helmholtz truncation error}
Denote $X_R=L^2((0,R);r^2\mathrm{d}r)$. Assume that $f$ is supported in $B_R$.
By a calculation similar to that in Section \ref{subsec:The Helmholtz PML problem}, we have
$$
u=\sum_{l=0}^\infty\sum_{m=-l}^l u_{lm}(r)Y_l^m(\theta,\phi),
\quad \text{where}\quad 
u_{lm}(r)=(\mathcal{N}_l f_{lm})(r)
$$
Denote $e=\hat u-u$. From \eqref{power-Helmholtz-representation}, we have
\begin{align*}
e=\sum_{l=0}^\infty\sum_{m=-l}^l
(\mathcal R_lf_{lm})j_l(\kappa r)Y_l^m,\quad \nabla e=\sum_{l=0}^\infty\sum_{m=-l}^l
(\mathcal R_lf_{lm})\nabla(j_l(\kappa r)Y_l^m),
\end{align*}
where $\mathcal R_l$ is defined by \eqref{power-reflection-functional}.
Note that for any smooth function $w$, there holds
\begin{align}\label{nabla_w(r)Y_lm}
\nabla(w(r)Y_l^m)=w'(r)\bm{Y}_{lm}+\frac{\sqrt{l(l+1)}w(r)}{r}\bm{U}_{lm},\quad \text{where}\ \bm{U}_{00}:=\mathbf{0}. 
\end{align}
Spherical Bessel recurrences
\cite[Eqs.10.51.1--10.51.2]{NIST:DLMF} then imply that for $l\in\mathbb{N}_0$,%
\begin{equation}\label{scalar-gradient-norm}
\|\nabla(j_l(\kappa r)Y_l^m)\|_{\bm L^2(B_R)}^2
=\kappa^2\left(
\frac{l}{2l+1}\|j_{l-1}(\kappa r)\|_{X_R}^2
+\frac{l+1}{2l+1}\|j_{l+1}(\kappa r)\|_{X_R}^2
\right)
\end{equation}
where $j_{l-1}$ is omitted for $l=0$.
By the orthogonality of spherical harmonics, we have%
\begin{equation}\label{power-error-norms}
\begin{aligned}
\|e\|_{L^2(B_R)}^2
&=\sum_{l=0}^\infty\sum_{m=-l}^l|\mathcal R_lf_{lm}|^2\|j_l(\kappa r)\|_{X_R}^2,  \\
\|\nabla e\|_{\bm L^2(B_R)}^2
&=\sum_{l=0}^\infty\sum_{m=-l}^l|\mathcal R_lf_{lm}|^2
\|\nabla(j_l(\kappa r)Y_l^m)\|_{\bm L^2(B_R)}^2.
\end{aligned}
\end{equation}
Let $\nu=l+1/2$. Applying the Cauchy-Schwarz inequality and 
Lemma~\ref{lemma:power-sector-reflection} yields
\begin{align}\label{estimate-Rl-0R}
|\mathcal R_lf_{lm}|
\leq\kappa\left|\frac{h_l(\hat z)}{j_l(\hat z)}\right|
\|j_l(\kappa r)\|_{X_R}\|f_{lm}\|_{X_R}\lesssim \kappa e^{-2\eta_\nu(\hat R)}\|j_l(\kappa r)\|_{X_R}\|f_{lm}\|_{X_R}.
\end{align}
Substituting \eqref{scalar-gradient-norm} and \eqref{estimate-Rl-0R} into \eqref{power-error-norms},  we obtain ($\|j_{l-1}(\kappa r)\|_{X_R}$ is omitted for $l\!=\!0$)
\begin{align}\label{Helmholtz_convergence_error_ing}
\kappa^2\|e\|_{L^2(B_R)}^2+\|\nabla e\|_{\bm L^2(B_R)}^2\lesssim \sum_{l=0}^\infty\sum_{m=-l}^l \sum_{q=l-1}^{l+1}\kappa^4e^{-4\eta_\nu(\hat{R})}\|j_{q}(\kappa r)\|_{X_R}^4\|f_{lm}\|_{X_R}^2.
\end{align} 
To proceed, we use the following lemma, proved at the end of this subsection.
\begin{lemma}\label{lem:weighted-radial-norm}
 Let $\kappa\gtrsim1$ and $\nu=l+1/2$ with $l\in\mathbb N_0$. Then
$$
\|j_l(\kappa r)\|_{X_R}
\leq C\left(1+\frac{\nu}{\kappa R}\right)^{-1}\kappa^{-3/2} e^{-\kappa d}e^{\eta_\nu(\hat R)}.
$$
\end{lemma}
Applying Lemma \ref{lem:weighted-radial-norm} and Lemma~\ref{lemma:power-phase-order} (take $r=\hat{R}$), we have
\begin{equation}\label{estimate-j_q}
\begin{aligned}
\|j_q(\kappa r)\|_{X_R}\lesssim \kappa^{-3/2}e^{-\kappa d}e^{\eta_{\nu}(\hat{R})},\quad q\in \{l-1, l, l+1\}\cap \mathbb{N}_0.
\end{aligned}
\end{equation}
Substituting \eqref{estimate-j_q} into \eqref{Helmholtz_convergence_error_ing} and  using the Parseval identity, this proves \eqref{Helmholtz-exponential-error}.
\begin{proof}[Proof of Lemma~\ref{lem:weighted-radial-norm}]
Let $\epsilon>0$ be determined later. For $\nu>\kappa (R+\epsilon)$,  we have
$$
\eta_\nu(R)-\eta_\nu(r)\geq (1-r/R)\sqrt{\nu^2-\kappa^2R^2},\quad r\in (0,R)
$$
by taking $z=\kappa R/\nu$ and $\Theta=\kappa r/\nu$ in Lemma \ref{lem:phase-gap-real-endpoint}. Thus using \eqref{power-Bessel-envelope-input} and \eqref{power-envelope} yields
\begin{align*}
e^{-2\eta_{\nu}(R)}\|j_l(\kappa r)\|_{X_R}^2
&\!\leq\! C\int_0^R\!r^2b^2_\nu(r) e^{-2[\eta_{\nu}(R)-\eta_\nu(r)]}\mathrm{d} r\\
&\leq \frac{CR}{\kappa\sqrt{\nu^2-\kappa^2R^2}}\int_0^R\!\! e^{-2(1-r/R)\sqrt{\nu^2-\kappa^2R^2}}\mathrm{d} r\\
&\leq \frac{CR^2}{\kappa(\nu^2-\kappa^2R^2)}
\leq C\left(1+\frac{2R}{\epsilon}\right) \left(1+\frac{\nu}{\kappa R}\right)^{-2}\kappa^{-3}
\end{align*}
Together with \eqref{phase estimate of eta}, we have
$$
e^{-2\eta_{\nu}(\hat{R})}\|j_l(\kappa r)\|_{X_R}^2\leq C(1+2R\epsilon^{-1})\left(1+\frac{\nu}{\kappa R}\right)^{-2}\kappa^{-3}e^{-2\kappa d}.
$$
For $\nu\leq\kappa (R+\epsilon)$, we claim that there exists $c_1>0$ independent of $\kappa$ such that
\begin{align}\label{lower:phase estimate of eta}
\eta_{\nu}(\hat{R})-\eta_{\nu}(R)\geq \kappa d+c_1\epsilon\kappa.
\end{align}
We will postpone the proof of \eqref{lower:phase estimate of eta} to the end of this lemma. 
Now following \eqref{power-Bessel-envelope-input},
Lemma~\ref{lemma:power-phase-properties}(i)  and 
\eqref{power-envelope-integral}, we have
\begin{align}\label{estimate-jl-XR}
\|j_l(\kappa r)\|_{X_R}
\leq C e^{\eta_\nu(R)}\|b_\nu\|_{X_R}
\leq C\kappa^{-1}e^{\eta_\nu(R)},\quad l\in \mathbb{N}_0.
\end{align}
Since  $1+\nu/(\kappa R)<2+\epsilon/R$, we can then deduce from \eqref{estimate-jl-XR} and \eqref{lower:phase estimate of eta} that
$$
e^{-2\eta_{\nu}(\hat{R})}\|j_l(\kappa r)\|_{X_R}^2
\leq C(2+\epsilon R^{-1})^2\left(1+\frac{\nu}{\kappa R}\right)^{-2} \kappa^{-2}e^{-2\kappa d-2c_1\epsilon \kappa}.
$$
This indicates the lemma holds if $\epsilon$ is independent of $\kappa$.  
It remains to prove  \eqref{lower:phase estimate of eta}. 

Denote $\nu_0=\kappa(R+2\epsilon)$. Applying \eqref{phase estimate of eta} at $\nu_0$, we have
\begin{align}\notag
\eta_\nu(\hat{R})-\eta_\nu(R)
&=\eta_{\nu_0}(\hat{R})-\eta_{\nu_0}(R)+( \eta_\nu(\hat{R})-\eta_{\nu_0}(\hat{R}))-(\eta_\nu(R)-\eta_{\nu_0}(R))\\
&\geq  \kappa d-\int_\nu^{\nu_0}\frac{\mathrm{d}}{\mathrm{d}\rho}
 [\eta_\rho(\hat R)-\eta_\rho(R)] \mathrm{d}\rho.\label{lower:phase estimate of eta 1}
\end{align}%
Denote $
\Lambda_\rho(r)\!:=\!\ln\left(|
\rho\!+\!\sqrt{\rho^2-\kappa^2\tilde r^2}|/|\kappa\tilde r|\right)$. Following \eqref{deta_drho}-\eqref{lowerbd-log v+w}, we have
$$
-\frac{\mathrm{d}}{\mathrm{d}\rho}
 [\eta_\rho(\hat R)-\eta_\rho(R)]
=\Lambda_\rho(\hat{R})-\Lambda_\rho(R)
$$
and  $\Lambda_\rho\geq 0$. In particular, $\Lambda_\rho(R)=0$ if and only if $\rho\leq\kappa R$. Therefore, 
\begin{align*}
-\int_\nu^{\nu_0}\frac{\mathrm{d}}{\mathrm{d}\rho}
 [\eta_\rho(\hat R)-\eta_\rho(R)] \mathrm{d}\rho
 &\geq \int_{\kappa (R+\epsilon)}^{\kappa(R+2\epsilon)}\Lambda_\rho(\hat{R})\mathrm{d}\rho-\int_{\kappa R}^{\kappa (R+2\epsilon)}\Lambda_\rho(R)\mathrm{d} \rho.
\end{align*}
Since 
$\Lambda_\rho$ is increasing with respect to $\rho>0$,  we have
$$
\int_{\kappa (R+\epsilon)}^{\kappa(R+2\epsilon)} \Lambda_\rho(\hat{R})\mathrm{d} \rho
\geq \epsilon \kappa \Lambda_{\kappa R}(\hat{R}),\quad \int_{\kappa R}^{\kappa(R+2\epsilon)} \Lambda_\rho(R)\mathrm{d} \rho\leq 2\epsilon \kappa \Lambda_{\kappa (R+2\epsilon)}(R).
$$
%
Take $c_1=\Lambda_{\kappa R}(\hat{R})/3$ and $\epsilon=R(\cosh c_1-1)/2$. We have $\Lambda_{\kappa (R+2\epsilon)}(R)=c_1$ and then
\eqref{lower:phase estimate of eta 1} indicates \eqref{lower:phase estimate of eta} since  $c_1$ is independent of $\kappa$. This completes the proof.
\end{proof}
\subsection{Maxwell truncation error}
Assume that $\bm{f}\in \bm{L}^2(\mathbb{R}^3)$ is supported in $B_R$.
Following \cite[Eqs.~(2.4)--(2.6)]{ChenChen2008}, in  $\mathbb{R}^3\setminus\overline{B_R}$, the solution $\bm{E}$ to  \eqref{Maxwell equations}
can be written as
\begin{equation}\label{power-Maxwell-outgoing-expansion}
\bm E=\sum_{l=1}^{\infty}\sum_{m=-l}^{l}
\left[a_{lm}^{\mathrm{out}}h_l(\kappa r)\bm V_{lm}
+\frac{b_{lm}^{\mathrm{out}}}{\kappa}
\curl \bigl(h_l(\kappa r)\bm V_{lm}\bigr)\right],
\qquad r>R.
\end{equation}
It is easy to check that, for either $z_l(z)=h_l(z)$ or $j_l(z)$,
\begin{align}
\kappa^{-1}\curl 
\bigl(z_l(\kappa r)\bm V_{lm}\bigr)=\frac{\sqrt{l(l+1)}z_l(\kappa r)}{\kappa r}\bm Y_{lm}
+\frac{z_l(\kappa r)+\kappa rz_l'(\kappa r)}
{\kappa r}\bm U_{lm}.
\label{regular-vector-wave}
\end{align}
Denote $\bm W_{lm}:=\kappa^{-1}\curl (j_l(\kappa r)\bm{V}_{lm})$.  The  coefficients $a_{lm}^{\mathrm{out}}$ and $b_{lm}^{\mathrm{out}}$ in \eqref{power-Maxwell-outgoing-expansion} are 
\begin{align}\label{express coeffi-a-b-out}
a_{lm}^{\mathrm{out}}
=\mathbf i\kappa
\int_{B_R}\bm f\cdot
\overline{j_l(\kappa r)\bm V_{lm}}\,\mathrm{d}\bm x,\qquad b_{lm}^{\mathrm{out}}
=\mathbf i\kappa
\int_{B_R}\bm f\cdot\overline{\bm W_{lm}}\,\mathrm{d}\bm x.
\end{align}
Indeed, for either 
$\bm\Phi=j_l(\kappa r)\bm V_{lm}$ or $\bm\Phi=\bm W_{lm}$,
since
$\curl \,\curl \,\bm\Phi=\kappa^2\bm\Phi$,  we have
\begin{align}\notag
\int_{B_R}\bm f\cdot\overline{\bm\Phi}\,\mathrm{d}\bm x
&=\int_{B_r}
\left[
\curl \,\curl \,\bm E
\cdot\overline{\bm\Phi}
-\bm E\cdot
\curl \,\curl \,\overline{\bm\Phi}
\right]\mathrm{d}\bm x\\
&=\int_{\partial B_r}
\left[
(\bm n\times\curl \,\bm E)
\cdot\overline{\bm\Phi}
+(\bm n\times\bm E)
\cdot\curl \,\overline{\bm\Phi}
\right]\mathrm{d}s,\quad r>R.  \label{Green formulation} 
\end{align}
Substituting \eqref{power-Maxwell-outgoing-expansion} and using
\eqref{regular-vector-wave},  the VSH orthogonality yields
\[
\begin{aligned}
\int_{B_R}\bm f\cdot
\overline{j_l(\kappa r)\bm V_{lm}}\,\mathrm{d}\bm x
&=a_{lm}^{\mathrm{out}}\kappa r^2
\bigl[h_l(\kappa r)j_l'(\kappa r)-h_l'(\kappa r)j_l(\kappa r)\bigr]
=-\frac{\mathbf i}{\kappa}a_{lm}^{\mathrm{out}},\\
\int_{B_R}\bm f\cdot\overline{\bm W_{lm}}\,\mathrm{d}\bm x
&=b_{lm}^{\mathrm{out}}\kappa r^2
\bigl[h_l(\kappa r)j_l'(\kappa r)-h_l'(\kappa r)j_l(\kappa r)\bigr]
=-\frac{\mathbf i}{\kappa}b_{lm}^{\mathrm{out}},
\end{aligned}
\]
where we used the Wronskian
$j_l(z)h_l'(z)-j_l'(z)h_l(z)=\mathbf i z^{-2}$, see
\cite[Eq.~10.50.1]{NIST:DLMF}.
\begin{lemma} \label{maxwell-error-formu}
Let $\bm{e}=\hat{\bm{E}}-\bm{E}$. Then $\bm{e}\in \bm{H}(\curl, B_R)$ can be represented as 
\begin{equation}\label{power-Maxwell-error-expansion}
\bm e=\sum_{l=1}^{\infty}\sum_{m=-l}^{l}
\left[a_{lm}j_l(\kappa r)\bm V_{lm}
+b_{lm}\bm{W}_{lm}\right],
\qquad 0<r<R,
\end{equation}
where the coefficients $a_{lm}$ and $b_{lm}$ in \eqref{power-Maxwell-error-expansion} are determined by
\begin{align*}
a_{lm}=-\mathbf{i} \kappa\frac{h_l(\hat z)}{j_l(\hat z)}\int_{B_R}\bm f\cdot
\overline{j_l(\kappa r)\bm V_{lm}}\,\mathrm{d}\bm x, \quad 
b_{lm}=-\mathbf{i} \kappa\frac{h_l(\hat z)+\hat z h_l'(\hat z)}
{j_l(\hat z)+\hat z j_l'(\hat z)}\int_{B_R}\bm f\cdot\overline{\bm W_{lm}}\,\mathrm{d}\bm x.
\end{align*}
\end{lemma}
\begin{proof}
Since $\bm{E}$ and $\hat{\bm{E}}$ solve \eqref{Maxwell equations} and \eqref{eq:maxwell} respectively, it follows that $\bm{e}$ solves 
\begin{align*}
\curl \,\curl \, \bm{e}-\kappa^2\bm{e}=\bm{0},\quad \text{in}\ B_R.
\end{align*}
Since $\mathbf{div}\, \bm{e}=0$, we have
$-\Delta\bm e-\kappa^2\bm e=\bm0$.
Thus $\bm e$ is smooth in $B_R$, and then $\bm e$ has the form of  \eqref{power-Maxwell-error-expansion}, which is a consequence of
\cite[Theorem~2.48]{MR3288313}.

 Let $\gamma_T^-$ and $\gamma_T^+$ denote the tangential traces
on $\Gamma_R$ taken from $B_R$ and the PML layer, respectively, that is, 
$
\gamma_T^-\bm v
:=(\bm v|_{\Omega}\times\hat{\bm x})|_{\Gamma_R},
\gamma_T^+\bm v
:=(\bm v|_{\hat\Omega}\times\hat{\bm x})|_{\Gamma_R}.
$ 
Then
$$
[\hat{\bm{E}}\times \hat{\bm{x}}]=[\bm{E}\times \hat{\bm x}]=0,\quad [\mathbb A\curl \,\hat{\bm E}\times \hat{\bm x}]=[\curl \,{\bm E}\times \hat{\bm x}]=0\ \ \text{on}\ \Gamma_R
$$
and $\bm f=\bm 0$ in $\hat{\Omega}$ imply that in the PML layer, $\hat{\bm E}$ satisfies
\begin{subequations}\label{eq:maxwell in PML}
\begin{align}
&\curl (\mathbb A\curl \,\hat{\bm E})
-\kappa^2\mathbb A^{-1}\hat{\bm E}
=\bm{0}\quad \text{in }\hat{\Omega},\quad \hat{\bm E}\times\hat{\bm x}=\bm0\quad \text{on }\hat{\Gamma}, \label{stretched Maxwell equation in PML 1}\\
&\gamma_T^+\hat{\bm E}
=\gamma_T^+\bm E+\gamma_T^-\bm e,
\quad \gamma_T^+\!\left(\mathbb A\curl \,\hat{\bm E}\right)
=\gamma_T^+\!\left(\curl \,\bm E\right)
+\gamma_T^-\!\left(\curl \,\bm e\right)\quad \text{on }\Gamma_R.
\label{stretched Maxwell equation in PML 2}
\end{align}
\end{subequations}
As in the proof of
\cite[Lemma~5.1]{ChenChen2008}, the solution $\hat{\bm{E}}$ can be expanded as
\begin{equation*}
\hat{\bm E}\!=\!\mathbb B^{T}\sum_{l=1}^{\infty}\sum_{m=-l}^{l}
\!\!\left\{
[A_{lm}h_l(\kappa\tilde r)\!+\!B_{lm}j_l(\kappa\tilde r)]\bm V_{lm}
\!+\!\frac1\kappa\widetilde{\curl }
\bigl([C_{lm}h_l(\kappa\tilde r)\!+\!D_{lm}j_l(\kappa\tilde r)]\bm V_{lm}\bigr)
\right\}
\end{equation*}
where 
for either $z_l(z)=h_l(z)$ or $j_l(z)$, 
$$
\frac1\kappa\widetilde{\curl }\left(z_l(\kappa\tilde r)\bm{V}_{lm}\right)=\frac{\sqrt{l(l+1)} z_l(\kappa\tilde r)}{\kappa\tilde r}\bm{Y}_{lm}+\frac{z_l(\kappa\tilde r)+\kappa\tilde rz_l'(\kappa\tilde r)}{\kappa\tilde r}\bm{U}_{lm}.
$$
Note that 
$\mathbb{B}(\bm Y_{lm}, \bm U_{lm}, \bm V_{lm})\!=\!(\alpha\bm Y_{lm},  \beta\bm U_{lm}, \beta\bm V_{lm})$ and $\beta(R)\!=\!1$.
 Then \eqref{stretched Maxwell equation in PML 2} implies 
\[
\begin{pmatrix}
h_l(\kappa R)&j_l(\kappa R)\\
h_l(\kappa R)+\kappa Rh_l'(\kappa R)&j_l(\kappa R)+\kappa Rj_l'(\kappa R)
\end{pmatrix}
\begin{pmatrix}
A_{lm}-a_{lm}^{\mathrm{out}}&C_{lm}-b_{lm}^{\mathrm{out}}\\
B_{lm}-a_{lm}&D_{lm}-b_{lm}
\end{pmatrix}=0.
\]
 By the Wronskian identity 
$j_l(z)h_l'(z)-j_l'(z)h_l(z)=\mathbf i z^{-2}$, we have 
$$A_{lm}=a_{lm}^{\mathrm{out}},\quad B_{lm}=a_{lm},\quad
C_{lm}=b_{lm}^{\mathrm{out}},\quad D_{lm}=b_{lm}.$$
Finally, since $\hat{\bm E}\times\hat{\bm x}=\bm 0$ on $\hat\Gamma$, we further have
$$
a_{lm}^{\mathrm{out}}h_l(\hat z)+a_{lm}j_l(\hat z)=0,\quad
b_{lm}^{\mathrm{out}}[h_l(\hat z)+\hat z h_l'(\hat z)]
+b_{lm}[j_l(\hat z)+\hat z j_l'(\hat z)]=0.
$$
Since $j_l(\hat z)\neq 0$ and $j_l(\hat z)+\hat z j_l'(\hat z)\neq 0$, we conclude this lemma by applying \eqref{express coeffi-a-b-out}.
\end{proof}

We now prove Theorem \ref{thm:Maxwell-exponential-error} by an argument  similar to that in Section \ref{subsection:Helmholtz truncation error}.
\begin{proof}[Proof of Theorem \ref{thm:Maxwell-exponential-error}]
Applying Lemma \ref{maxwell-error-formu} and \eqref{regular-vector-wave} and using the orthogonality of VSH,  we deduce that
\begin{align}\label{maxwell-error-norm}
\|\bm{e}\|_{\bm{L}^2(B_R)}^2&=\sum_{l=1}^\infty\sum_{m=-l}^{l}\left( |a_{lm}|^2\|j_l(\kappa r)\|_{X_R}^2+|b_{lm}|^2\|\bm{W}_{lm}\|_{\bm{L}^2(B_R)}^2\right),\\
\kappa^{-2}\|\curl \,\bm{e}\|_{\bm{L}^2(B_R)}^2&=\sum_{l=1}^\infty\sum_{m=-l}^{l}\left( |b_{lm}|^2\|j_l(\kappa r)\|_{X_R}^2+|a_{lm}|^2\|\bm{W}_{lm}\|_{\bm{L}^2(B_R)}^2\right).
\label{maxwell-curl-error-norm}
\end{align}
Let $\nu=l+1/2$ with $l\in\mathbb{N}$ and write
$$
\bm{f}=\tilde{f}_{00}^{(1)}(r)\bm{Y}_{00}(\hat{\bm{x}})+\sum_{l=1}^{+\infty}\sum_{m=-l}^{l}\left(\tilde{f}_{lm}^{(1)}(r)\bm{Y}_{lm}+\tilde{f}_{lm}^{(2)}(r)\bm{U}_{lm}+\tilde{f}_{lm}^{(3)}(r)\bm{V}_{lm}\right). 
$$
 By the Cauchy-Schwarz inequality and Lemma \ref{lemma:power-sector-reflection}, the orthogonality of VSH gives
  \begin{align}\label{maxwell-est-a-b 1}
&|a_{lm}|
\lesssim \kappa e^{-2\eta_{\nu}(\hat{R})}\|j_{l}(\kappa r)\|_{X_R}\|\tilde{f}^{(3)}_{lm}\|_{X_R}\\
&|b_{lm}|
\lesssim \kappa e^{-2\eta_{\nu}(\hat{R})}\|\bm{W}_{lm}\|_{\bm{L}^2(B_R)}\left(\|\tilde{f}^{(1)}_{lm}\|_{X_R}+\|\tilde{f}^{(2)}_{lm}\|_{X_R}\right)\label{maxwell-est-a-b 2}
\end{align}
Substituting \eqref{maxwell-est-a-b 1}-\eqref{maxwell-est-a-b 2} into \eqref{maxwell-error-norm}-\eqref{maxwell-curl-error-norm}, we have
\begin{align}
&\kappa^{2}\|\bm e\|_{\bm{L}^2(B_R)}^2+\|\curl \,\bm{e}\|_{\bm{L}^2(B_R)}^2
\notag
\\ 
&\quad\leq  \sum_{l=1}^\infty\sum_{m=-l}^{l} \kappa^2 \left(|a_{lm}|^2+|b_{lm}|^2\right)\left(\|j_l(\kappa r)\|_{X_R}^2+\|\bm{W}_{lm}\|_{\bm{L}^2(B_R)}^2\right)
\notag
\\
&\quad\lesssim \sum_{l=1}^\infty\sum_{m=-l}^{l}\kappa^4 e^{-4\eta_{\nu}(\hat{R})}\left(\|j_l(\kappa r)\|_{X_R}^4+\|\bm{W}_{lm}\|_{\bm{L}^2(B_R)}^4\right)\left(\sum_{j=1}^3\|\tilde{f}^{(j)}_{lm}\|_{X_R}^2\right)\label{Maxwell_convergence_error_ing}
\end{align}
From \eqref{regular-vector-wave} and the spherical Bessel recurrences
\cite[Eqs.~10.51.1--10.51.2]{NIST:DLMF},
we have
\begin{align}\label{identity-Wlm-norm}
\|\bm W_{lm}\|_{\bm L^2(B_R)}^2=\frac{l+1}{2l+1}\|j_{l-1}(\kappa r)\|_{X_R}^2
+\frac{l}{2l+1}\|j_{l+1}(\kappa r)\|_{X_R}^2,
\qquad l\in\mathbb{N}.
\end{align}
Substituting \eqref{identity-Wlm-norm} and \eqref{estimate-j_q} into \eqref{Maxwell_convergence_error_ing} and using the Parseval identity yield \eqref{maxwell-convergence-f}.
\end{proof}

\subsection{Sharpness of the truncation error}
\label{subsec:helmholtz-truncation-sharpness}
In this subsection, we provide a numerical example to show that for the Helmholtz PML truncation error, the bound $\kappa^{-1}e^{-2\kappa d}$ in Theorem \ref{thm:Helmholtz-exponential-error} is asymptotically optimal, that is,  there exists a sequence of sources $f_\kappa$ supported in $B_R$ such that the corresponding solutions $u$ and $\hat{u}$ satisfy
\begin{align}\label{helmholtz-sharpness-normalized-error}
\kappa\|\hat u\!-\!u\|_{L^2(B_R)}
\!+\!\|\nabla(\hat u\!-\!u)\|_{\bm L^2(B_R)}\!\eqsim\!
\kappa^{-1}e^{-2\kappa d}
\|f_\kappa\|_{L^2(B_R)}, \quad \text{as} \quad \kappa\to+\infty.
\end{align}
Take $f_\kappa\!=\!\chi j_l(\kappa r)Y_l^0/\|j_l(\kappa r)\|_{X_R}$ where the function $\chi$ equals 1 in $B_R$ and zero outside. 

\begin{figure}[H]
\centering
\includegraphics[width=.65\linewidth]{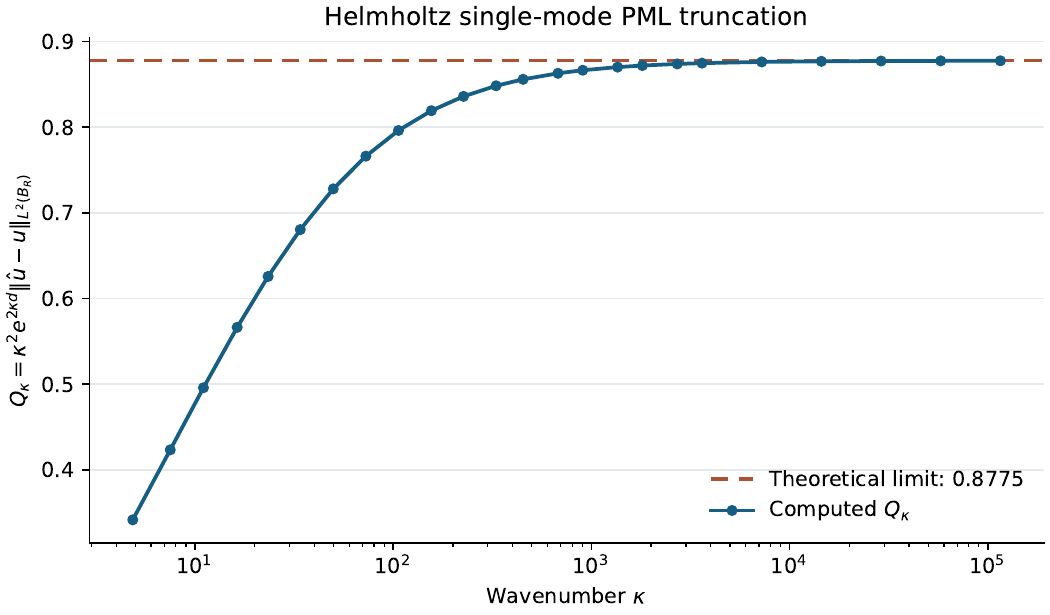}
\caption{Asymptotic optimality of the Helmholtz truncation error. 
}
\label{fig:helmholtz-truncation-sharpness}
\end{figure}

Following \eqref{power-reflection-functional} and \eqref{power-error-norms}, we have
\begin{equation*}
Q_\kappa:=\kappa^2e^{2\kappa d}\|\hat u-u\|_{L^2(B_R)}
=\kappa^3e^{2\kappa d}
\left|\frac{h_l(\hat z)}{j_l(\hat z)}\right|
\|j_l(\kappa r)\|_{X_R}^2 .
\end{equation*}
Let $\nu=l+1/2$. To attain equality in the lower bound \eqref{phase estimate of eta}, we fix
\begin{align*}
\frac{\nu}{\kappa R}=\rho_*:=\sqrt{1+
\frac{R^2S^2(\hat R)}
{|\tilde{\hat R}|^2\bigl(|\tilde{\hat R}|^2-R^2\bigr)}}.
\end{align*}
For the numerical test, take $R=1$, $\hat R=1.2$, and $\hat{S}=0.8$,
so that $\rho_*\approx1.13353442$ and $d\approx0.57646135$.
Figure~\ref{fig:helmholtz-truncation-sharpness}
shows that $Q_\kappa$ approaches the theoretical limit (which can be proved using a large-order argument for Bessel functions), that is,
$$
Q_\kappa\to 1/[4(\rho_*^2-1)]=0.8775,\quad \text{as}\quad \kappa\to+\infty. 
$$
The numerical result confirms \eqref{helmholtz-sharpness-normalized-error}, which indicates that the bound $O(\kappa^{-1}e^{-2\kappa d})$ is asymptotically optimal, in the sense that no improvement can be made to either the exponential rate or the wavenumber-dependent prefactor.

For the Maxwell PML truncation error,  by taking $\bm{f}_\kappa=\chi j_l(\kappa r)\bm{V}_{l0}/\|j_l(\kappa r)\|_{X_R}$, a  parallel result also holds. The argument is analogous and is omitted.

 \appendix
  \section{Proof of Lemma \ref{lem:phase-gap-real-endpoint}}\label{app:phase-estimates}
Set
$
t_*:=\left|\frac{1+\sqrt{1-\Theta^2}}{\Theta}\right|$ and $\hat{t}:=\left|\frac{1+\sqrt{1-z^2}}z\right|.
$
Since $|1+\sqrt{1-z^2}|^2
=1+|1-z^2|+2\Re\sqrt{1-z^2}\geq |z|^2$,
we have $\hat{t}\geq1$ and  similarly $t_*\geq1$. Introduce the auxiliary function  
 $$F(t)=\Theta(t-t^{-1})/2-\ln t,\quad \text{for}\ t\geq1.$$
By~\eqref{power-phase-real}, we get $F(t_*)=-\Re\xi(\Theta)$. If $\Theta\geq1$, then $t_*=1$ and
$
F'(t)
\geq(\Theta-1)/t\geq0.
$\\
If $0<\Theta<1$, then $\Theta(t_*+t_*^{-1})/2=1$ and
$
F'(t)=\frac\Theta{2t}
\left[(t+t^{-1})-(t_*+t_*^{-1})\right].
$
Consequently, 
 $F(t)\geq F(t_*)$ for any $t\in[1,+\infty)$. In particular, taking $t=\hat{t}$, we have
\begin{equation}\label{abstract-phase-gap-intermediate}
 -\Re\xi(\Theta)=F(t_*)\leq F(\hat{t}\,)=\frac{\Theta(\hat{t}-\hat{t}^{-1})}{2}-\ln \hat{t}.
\end{equation}
Next, we estimate $\Re[\xi(\Theta)-\xi(z)]$.
Since $\hat{t}^{-1}=|1-\sqrt{1-z^2}|/|z|$, using  \eqref{power-square-root-convention}, we have
\begin{equation}\label{abstract-phase-square-root}
\begin{aligned}
\left(\Re\sqrt{1-z^2}\right)^2
&=\frac{|1-z^2|+1-\Re(z^2)}2=(\Im z)^2+\frac{1+|1-z^2|-|z|^2}{2}\\
&=(\Im z)^2+\frac{|z|^2}{4}(\hat{t}-\hat{t}^{-1})^2,
\end{aligned}
\end{equation}
where the second equality  used $|z|^2-\Re(z^2)=2(\Im z)^2$. Hence, using \eqref{power-phase} and \eqref{abstract-phase-square-root},
$$
-\Re\xi(z)=\Re\sqrt{1-z^2}-\ln\hat{t}=\sqrt{(\Im z)^2+\frac{|z|^2}{4}(\hat{t}-\hat{t}^{-1})^2}-\ln\hat{t}.
$$
By using \eqref{abstract-phase-square-root} and the Cauchy-Schwarz inequality, we obtain
$$
\Re[\xi(\Theta)-\xi(z)]\geq\sqrt{(\Im z)^2+\frac{|z|^2}{4}(\hat{t}-\hat{t}^{-1})^2}-\frac{\Theta(\hat{t}-\hat{t}^{-1})}{2}\geq\Im z\sqrt{1-\frac{\Theta^2}{|z|^2}}.
$$
Also from \eqref{abstract-phase-square-root}, we have $(\hat{t}-\hat{t}^{-1})\leq 2\Re\sqrt{1-z^2}/|z|$. Using \eqref{power-phase} and \eqref{abstract-phase-gap-intermediate} again, 
$$
\Re[\xi(\Theta)-\xi(z)]\geq\Re\sqrt{1-z^2}-\frac{\Theta(\hat{t}-\hat{t}^{-1})}{2}\geq \left(1-\frac{\Theta}{|z|}\right)\Re\sqrt{1-z^2}. \qed
$$

 \section{The uniform Bessel estimates}\label{app:kernel-routes}
In Section~\ref{app:Bessel-preliminary}, we establish the required
Bessel function bounds on the real
and imaginary axes.
These estimates are then used in Section~\ref{app:Bessel-proof}
to prove Lemma~\ref{Theorem:quadrant-Bessel-bound}
by the maximum-modulus principle.
\subsection{Auxiliary Airy and Bessel estimates}
\label{app:Bessel-preliminary}
We first introduce the Airy functions $\operatorname{Ai}$ and
$\operatorname{Bi}$, the standard solutions of Airy's equation
$y''(z)=z y(z)$. Both functions are entire and real-valued
on the real axis; see \cite[Section~9.2(i)--(ii)]{NISTHandbook2010}. Denote%
\begin{equation}\label{routeB-Airy-envelopes}
M_\pm(t):=(1+|t|)^{-1/4}
\exp\!\left(\pm\frac23(\max\{t,0\})^{3/2}\right).
\end{equation}%
The following lemma gives an upper bound of Airy functions on the real axis.
\begin{lemma}
\label{lemma:real-axis-Airy-envelopes}
There exists a constant $C>0$ such that, for every $t\in\mathbb R$,
\begin{equation}\label{routeB-Airy-envelope-bounds}
|\operatorname{Ai}(t)|\leq C M_-(t),
\qquad |\operatorname{Bi}(t)|\leq C M_+(t),
\end{equation}
\end{lemma}
\begin{proof}
For $t>1$, \cite[Eqs.~(9.7.15)--(9.7.16)]{NISTHandbook2010}
yield
\begin{align*}
|\operatorname{Ai}(t)|
\leq \frac{e^{-\frac23t^{3/2}}}{2\sqrt\pi\,t^{1/4}},\quad
|\operatorname{Bi}(t)|
\leq \frac{e^{\frac23t^{3/2}}}{\sqrt\pi\,t^{1/4}}
\left(1+\frac{5\pi}{48t^{3/2}}
e^{\frac{5\pi}{48t^{3/2}}}\right)
\leq \frac{3e^{\frac23t^{3/2}}}{2\sqrt{\pi}t^{1/4}}.
\end{align*}
For $t<-1$, we have $|\operatorname{Ai}(t)|\leq \sqrt{1/\pi}|t|^{-1/4}$ and $ |\operatorname{Bi}(t)|\leq \sqrt{1/\pi}|t|^{-1/4}$.
The estimate for $\operatorname{Ai}$ follows from
\cite[Theorem~7]{Krasikov2014}. The same proof applies to
$\operatorname{Bi}$, with the asymptotic formulas at infinity
replaced by \cite[Eqs.~(9.7.11)--(9.7.12)]{NISTHandbook2010}.
For $|t|\leq1$, both $\operatorname{Ai}$ and $\operatorname{Bi}$ are
positive, with $\operatorname{Ai}$ strictly decreasing and
$\operatorname{Bi}$ strictly increasing; see
\cite[Tables~9.9.1--9.9.2 and Eqs.~(9.2.3)--(9.2.6)]{NISTHandbook2010}.
Hence
\begin{align*}
|\operatorname{Ai}(t)|
\leq \operatorname{Ai}(-1)=0.5355608832\ldots,\quad
|\operatorname{Bi}(t)| \leq \operatorname{Bi}(1)=1.2074235949\ldots.
\end{align*}
Together, the estimates in these three cases prove
\eqref{routeB-Airy-envelope-bounds}.
\end{proof}

To proceed, following \cite[Chapter~11]{Olver1997}, we first introduce some necessary notation. 
Let $c<0$ be the largest negative root of
$\operatorname{Ai}(x)=\operatorname{Bi}(x)$. We define 
\[
\begin{aligned}
\mathcal M_J(t)&\!:=\!
\begin{cases}
\sqrt2\operatorname{Ai}(t),&t\geq c,\\
\bigl(\operatorname{Ai}(t)^2+\operatorname{Bi}(t)^2\bigr)^{1/2},&t<c,
\end{cases}\ \ \ \mathcal M_Y(t)\!:=\!
\begin{cases}
\sqrt2\operatorname{Bi}(t),&t\geq c,\\
\bigl(\operatorname{Ai}(t)^2+\operatorname{Bi}(t)^2\bigr)^{1/2},&t<c,
\end{cases}
\end{aligned}
\]
and the constant 
$
\lambda=\sup\{\pi|x|^{1/2}\mathcal{M}_J(x)\mathcal{M}_Y(x): x\in\mathbb{R}\}=1.04\cdots.
$

 Introduce
 the variable 
$$
\frac23\zeta^{3/2}(x)=\xi(x), \quad x>0; \quad \psi(\zeta)=\left(\frac{4\zeta}{1-x^2}\right)^{1/4}.
$$%
Set $\psi(0):=2^{1/3}$. Then  $\zeta(x)$ and $\psi(\zeta)$ are real
analytic on $(0,\infty)$ and $\mathbb{R}$, respectively. Moreover, $\zeta(x)$ strictly decreases
from $+\infty$ to $-\infty$, with $\zeta(1)=0$.
%

The following theorem is a consequence of  Airy expansions in \cite[Chapter~11]{Olver1997}.
\begin{theorem}
\label{thm:olver-Airy-expansions}
Let $B_0$ be the coefficient defined in
\cite[Chapter~11, Eq.~(10.06)]{Olver1997} with $s=0$,
and let $\mathcal V_{a,b}(g)$ denote the total variation
of $g$ on $(a,b)$. We have
\begin{align}
J_\nu(\nu x)
&=\frac{1}{1+\delta_1}\frac{\psi(\zeta)}{\nu^{1/3}}
\left[\operatorname{Ai}(\nu^{2/3}\zeta)
+\epsilon_{1,0}(\nu,\zeta)\right],
\label{routeB-Olver-Bessel-representations}\\
Y_\nu(\nu x)
&=-\frac{\psi(\zeta)}{\nu^{1/3}}
\left[\operatorname{Bi}(\nu^{2/3}\zeta)
+\epsilon_{1,1}(\nu,\zeta)\right]
\label{routeB-Olver-Y-representation}
\end{align}
valid for $\nu>0$ and $x>0$. And the terms $\delta_1$ and $\epsilon_{1,j}, j=0,1$ are bounded by
\begin{align}
|\delta_1|
&\leq\frac{2}{\nu}
\exp\left\{\frac{2\lambda}{\nu}\mathcal V_{-\infty,\infty}(|\zeta|^{1/2}B_0)\right\}\mathcal V_{-\infty,\infty}(|\zeta|^{1/2}B_0)\label{Olver-delta1-bounds}\\
|\epsilon_{1,0}(\nu,\zeta)|
&\leq\frac{2\mathcal M_J(\nu^{2/3}\zeta)}{\nu}
\exp\left\{\frac{2\lambda}{\nu}
\mathcal V_{\zeta,\infty}(|\zeta|^{1/2}B_0)\right\}
\mathcal V_{\zeta,\infty}(|\zeta|^{1/2}B_0),
\label{routeB-Olver-remainder-bounds}\\
|\epsilon_{1,1}(\nu,\zeta)|
&\leq\frac{2\mathcal M_Y(\nu^{2/3}\zeta)}{\nu}
\exp\left\{\frac{2\lambda}{\nu}
\mathcal V_{-\infty,\zeta}(|\zeta|^{1/2}B_0)\right\}
\mathcal V_{-\infty,\zeta}(|\zeta|^{1/2}B_0),
\label{routeB-Olver-Y-remainder}
\end{align}
where the total variation 
$
\mathcal V_{-\infty,\infty}(|\zeta|^{1/2}B_0)
$ is finite.
\end{theorem}

\begin{proof}
For $J_\nu(\nu x)$, by taking $n=0$ in \cite[Chapter~11, Eqs.~(10.18),
(10.20)--(10.21)]{Olver1997}, we obtain \eqref{routeB-Olver-Bessel-representations}, \eqref{Olver-delta1-bounds},
and \eqref{routeB-Olver-remainder-bounds}. The finiteness of $\mathcal V_{-\infty,\infty}(|\zeta|^{1/2}B_0)$ follows from
\cite[Chapter~11, Section~10.2]{Olver1997}.
For $Y_\nu(\nu x)$, by taking $u=\nu$, $n=0$,
and $(\alpha,\beta)=(-\infty,\infty)$ in \cite[Chapter~11, Theorem~7.1]{Olver1997},  the perturbed Airy equation
\[
\frac{\mathrm{d}^2W}{\mathrm{d}\zeta^2}
=(\nu^2\zeta+\chi(\zeta))W,\quad \text{with}\quad \chi(\zeta)
=\frac5{16\zeta^2}
+\frac{\zeta x^2(x^2+4)}{4(x^2-1)^3}
\]
has a $C^\infty$ solution given by
$
W_{1,1}(\nu,\zeta)
=\operatorname{Bi}(\nu^{2/3}\zeta)+\epsilon_{1,1}(\nu,\zeta),
$ 
where $\epsilon_{1,1}$ satisfies \eqref{routeB-Olver-Y-remainder}. It remains to prove that
$$
Y_\nu(\nu x)
=-\frac{\psi(\zeta)}{\nu^{1/3}}W_{1,1}(\nu,\zeta).
$$
Write $y(x):=-\nu^{-1/3}\psi(\zeta(x))
W_{1,1}(\nu,\zeta(x))$.  By the inverse Liouville transformation in
\cite[Chapter~11, Section~10.1]{Olver1997}, we deduce that $y(x)$ satisfies the Bessel equation
$$
x^2y''+xy'+\nu^2(x^2-1)y=0,\quad x>0.
$$
Thus, there exist constants $C_1$ and $C_2$ independent of $x$ such that
\[
y(x)
=C_1J_\nu(\nu x)+C_2Y_\nu(\nu x).
\]
To compute $C_1$ and $C_2$, we let $x\to+\infty$, that is, $\zeta\to-\infty$.

For fixed $\nu>0$,  Lemma~\ref{lemma:real-axis-Airy-envelopes} and the finiteness
of the total variation yield
\begin{align*}
\mathcal M_Y(\nu^{2/3}\zeta)=O((-\zeta)^{-1/4}),
\qquad
\mathcal V_{-\infty,\zeta}
(\lvert{\zeta}\rvert^{1/2}B_0)=o(1),\quad \zeta\to-\infty.
\end{align*}
Thus \eqref{routeB-Olver-Y-remainder}
implies $$\epsilon_{1,1}(\nu,\zeta)=o((-\zeta)^{-1/4}).$$
Moreover, 
 by the definition of $\zeta$ and \cite[Eq.(9.7.11)]{NISTHandbook2010}, we have
\begin{align*}
\frac23(-\zeta(x))^{3/2}=x-\pi/2+O(x^{-1}),\quad x\to+\infty,\\
\operatorname{Bi}(-t)
=\frac{1}{\sqrt\pi\,t^{1/4}}
\left[
\cos\left(\frac23t^{3/2}+\frac\pi4\right)
+O(t^{-3/2})
\right],
\qquad t\to+\infty.
\end{align*}
Write $\omega(x):=\nu x-\nu\pi/2-\pi/4$. Hence, as $x\to+\infty$,
$$
W_{1,1}(\nu,\zeta(x))
=-\frac{\sin\omega(x)+o(1)}
{\sqrt\pi\,\nu^{1/6}(-\zeta(x))^{1/4}}
$$
and then
\begin{align*}
\begin{aligned}
y(x)
=\frac{\sqrt2}{\sqrt{\pi\nu}\,(x^2-1)^{1/4}}
\bigl(\sin\omega(x)+o(1)\bigr)
=\left(\frac2{\pi\nu x}\right)^{1/2}
\bigl(\sin\omega(x)+o(1)\bigr).
\end{aligned}
\end{align*}
By \cite[Eq.~(10.7.8)]{NISTHandbook2010}, we also have\begin{align*}
\begin{aligned}
J_\nu(\nu x)
&=\left(\frac2{\pi\nu x}\right)^{1/2}
\bigl(\cos\omega(x)+o(1)\bigr),\\
Y_\nu(\nu x)
&=\left(\frac2{\pi\nu x}\right)^{1/2}
\bigl(\sin\omega(x)+o(1)\bigr),
\end{aligned}
\qquad x\to+\infty.
\end{align*}
Comparing these expansions yields  $C_1=0, C_2=1$. That completes the proof.
\end{proof}
\begin{remark}\label{remark:B0-total-variation}
(i) It has been computed in  \cite{QuWong1999} that
\[
\mathcal V_{-\infty,\infty}(|\zeta|^{1/2}B_0)
=0.105\ldots<0.11; 
\]
(ii) Applying a similar argument for $Y_\nu$ in Theorem \ref{thm:olver-Airy-expansions}  to $J_\nu$ with $x\to 0^+$, and using  \cite[Eq.~(5.6.1)]{NISTHandbook2010}, it can be found that
$$
1+\delta_1
=\frac{e^\nu\Gamma(\nu+1)}
{\sqrt{2\pi\nu}\,\nu^\nu},\quad\text{and}\quad 1<\frac{e^\nu\Gamma(\nu+1)}
{\sqrt{2\pi\nu}\,\nu^\nu}<e^{\frac1{12\nu}}
$$
valid for $\nu>0$, which gives a more precise estimate compared with \eqref{Olver-delta1-bounds}.
\end{remark}

We derive the real- and imaginary-axis   bounds for Bessel functions needed below.
\begin{lemma}[Real-axis Bessel bounds]
\label{lemma:real-axis-Bessel-bound}
Uniformly for $\nu\geq1/2$ and $x>0$,
\begin{align}
\begin{aligned}
|J_\nu(\nu x)|
&\leq C \psi(\zeta(x))\nu^{-1/3}
(1+\nu^{2/3}|\zeta(x)|)^{-1/4}e^{-\nu\Re\xi(x)},\\
|Y_\nu(\nu x)|
&\leq C \psi(\zeta(x))\nu^{-1/3}
(1+\nu^{2/3}|\zeta(x)|)^{-1/4}e^{\nu\Re\xi(x)},
\end{aligned}\label{routeB-real-input}
\end{align}
where $C$ is a constant independent of $\nu$ and $x$.
\end{lemma}
\begin{proof}
Using Lemma~\ref{lemma:real-axis-Airy-envelopes}, we have for every $t\in\mathbb{R}$, 
$$
\mathcal M_J(t)\leq \sqrt{2} M_-(t)\quad \text{and}\quad
\mathcal M_Y(t)\leq \sqrt{2} M_+(t).
$$
For $\nu\geq\tfrac12$, 
 \eqref{Olver-delta1-bounds},
Remark~\ref{remark:B0-total-variation}, and the constant $\lambda<1.1$ imply
\[
|\delta_1|\leq0.44e^{0.484}<0.72,
\qquad
|1+\delta_1|^{-1}\leq(1-|\delta_1|)^{-1}<4.
\]
And therefore Theorem~\ref{thm:olver-Airy-expansions} yields
\begin{align}
(1+\delta_1)^{-1}|\operatorname{Ai}(\nu^{2/3}\zeta)
+\epsilon_{1,0}(\nu,\zeta(x))|
&\leq CM_-(\nu^{2/3}\zeta(x)),
\label{routeB-J-leading-remainder}\\
|\operatorname{Bi}(\nu^{2/3}\zeta)
+\epsilon_{1,1}(\nu,\zeta(x))|
&\leq CM_+(\nu^{2/3}\zeta(x)).
\label{routeB-Y-leading-remainder}
\end{align}
By the definition of $\zeta$ and \eqref{power-phase-real}, we get
\begin{align}\label{zeta-Rexi}
\frac23(\max\{\nu^{2/3}\zeta(x),0\})^{3/2}=\nu\Re\xi(x),\quad \text{for}\ x>0.
\end{align}
Using 
\eqref{routeB-J-leading-remainder}--\eqref{zeta-Rexi}
in 
\eqref{routeB-Olver-Bessel-representations}--\eqref{routeB-Olver-Y-representation}
proves \eqref{routeB-real-input}. This completes the proof.
\end{proof}

\begin{lemma}[Imaginary-axis Bessel bounds]
\label{lemma:imaginary-axis-Bessel-bound}
Uniformly for $\nu\geq\tfrac12$ and $y>0$,
\begin{align}
|J_\nu(\mathbf{i}\nu y)|
&\leq C\nu^{-1/2}(1+y^2)^{-1/4}
e^{-\nu\Re\xi(\mathbf{i} y)},\notag\\
|H_\nu^{(1)}(\mathbf{i}\nu y)|
&\leq C\nu^{-1/2}(1+y^2)^{-1/4}
e^{\nu\Re\xi(\mathbf{i} y)},
\label{routeB-imaginary-input}
\end{align}
where $C$ is a constant independent of $\nu$ and $y$.
\end{lemma}
\begin{proof}
We first introduce the modified Bessel functions $I_\nu$ and $K_\nu$, which satisfy 
\begin{equation}\label{routeB-imaginary-axis-connections}
J_\nu(\mathbf{i}\nu y)=e^{\mathbf{i}\pi\nu/2}I_\nu(\nu y),\qquad
H_\nu^{(1)}(\mathbf{i}\nu y)=\frac2{\pi\mathbf{i}}e^{-\mathbf{i}\pi\nu/2}K_\nu(\nu y),\quad y>0.
\end{equation}

Write 
$E(y)=\sqrt{1+y^2}+\ln\frac{y}{1+\sqrt{1+y^2}}.$ By using \cite[Lemmas~5.1--5.2]{MR2192334}, we have
\begin{align}
|I_\nu(\nu y)|&\leq C\nu^{-1/2}(1+y^2)^{-1/4}e^{\nu E(y)}\times\frac1{1+\eta_1(\nu,\infty)},\notag\\
|K_\nu(\nu y)|&\leq C\nu^{-1/2}(1+y^2)^{-1/4}e^{-\nu E(y)}.
\label{routeB-modified-Bessel-bounds}
\end{align}
{By \cite[Chapter~10, Eq.~(7.11) and Exercise~7.1]{Olver1997}
and \cite[Eq.~(5.6.1)]{NISTHandbook2010}, we further have
\[
1+\eta_1(\nu,\infty)
=\frac{e^\nu\Gamma(\nu)}{\sqrt{2\pi}\,\nu^{\nu-1/2}}>1.
\]
The chosen branch yields
$\xi(\mathbf{i} y)=-E(y)-\mathbf{i}\pi/2$, so that
$E(y)=-\Re\xi(\mathbf{i} y)$.
Substituting these relations into \eqref{routeB-modified-Bessel-bounds}
and using \eqref{routeB-imaginary-axis-connections}
proves \eqref{routeB-imaginary-input}.} This completes the proof.
\end{proof}
\subsection{Proof of Lemma~\ref{Theorem:quadrant-Bessel-bound}}
\label{app:Bessel-proof}
For $0<r_0<1<r_1$, let $D_{r_0}^{r_1}=\{z\in\mathbb C_{++}:r_0<|z|<r_1\}$ be the quarter-annulus and $\Gamma_D=\Gamma_1\cup \Gamma_2\cup \Gamma_3\cup \Gamma_4$ be its boundary with
\begin{align*}
\Gamma_1\!=\![r_0,r_1],\quad \Gamma_2\!=\!\mathbf{i}[r_0,r_1],\quad
\Gamma_3\!=\!\{z\in\mathbb C_{++}:|z|\!=\!r_0\},\quad \Gamma_4\!=\!\{z\in\mathbb C_{++}:|z|\!=\!r_1\}.
\end{align*}
Write $d(z)=(1-z^2)^{1/4}$ in $\mathbb{C}_{++}$, extended continuously to the boundary.
Denote
\begin{equation}\label{routeB-analytic-functions}
F_\nu(z)=\nu^{1/2}d(z)e^{\nu\xi(z)}J_\nu(\nu z),
\qquad
G_\nu(z)=\nu^{1/2}d(z)e^{-\nu\xi(z)}H_\nu^{(1)}(\nu z)
\end{equation}
Clearly, $F_\nu$ and $G_\nu$ are analytic in $D_{r_0}^{r_1}$
and continuous in its closure $\overline{D_{r_0}^{r_1}}$. 

To prove \eqref{routeB-J}-\eqref{routeB-H}, we shall first estimate $F_\nu$ and $G_\nu$ on each $\Gamma_j,  j=1,2,3,4.$

\noindent (i) On the real segment $\Gamma_1$. Let $z=x>0$. Since $H_\nu^{(1)}=J_\nu+\mathbf{i} Y_\nu$, by Lemma~\ref{lemma:real-axis-Bessel-bound}, 
$$
|F_\nu(x)|,|G_\nu(x)|\leq C\nu^{1/6}|d(x)|\psi(\zeta(x))
(1+\nu^{2/3}|\zeta(x)|)^{-1/4}
\!=\!C
\left(\frac{\nu^{2/3}|\zeta(x)|}
{1+\nu^{2/3}|\zeta(x)|}\right)^{\frac14}\!\leq\! C.
$$
{(ii) On the imaginary segment $\Gamma_2$.} Let $z=\mathbf{i} y$ for $y>0$.
By Lemma \ref{lemma:imaginary-axis-Bessel-bound}, 
$$
|F_\nu(\mathbf{i} y)|\leq C,\quad |G_\nu(\mathbf{i} y)|\leq C.
$$
(iii) On the arc $\Gamma_3$. Let $z=r_0 e^{\mathbf{i} \theta}$ with $0< \theta<\pi/2$.
For fixed $\nu>0$, as $|z|\to 0$,
\begin{gather*}
J_\nu(\nu z)\sim\frac{(\nu z/2)^\nu}{\Gamma(\nu+1)},\qquad
H_\nu^{(1)}(\nu z)\sim-\frac{\mathbf{i}\Gamma(\nu)}{\pi}
\left(\frac2{\nu z}\right)^\nu,
\end{gather*}
see \cite[Eqs.~(10.7.3) and~(10.7.4)]{NISTHandbook2010};
and 
\begin{align*}
\xi(z)=\ln(2/z)-1+O(z^2),\qquad d(z)=1+O(z^2).
\end{align*}
Together with \cite[Eq.~(5.6.1)]{NISTHandbook2010}, we have for $\nu\geq1/2$,
\begin{equation*}
\left|\lim_{z\to0}F_\nu(z)\right|=\frac{\nu^{\nu+1/2}e^{-\nu}}{\Gamma(\nu+1)}\leq\sqrt{\frac1{2\pi}},
\quad
\left|\lim_{z\to0}G_\nu(z)\right|=\left|-\frac{\mathbf{i} e^{\nu}\Gamma(\nu)}{\pi \nu^{\nu-1/2}}\right|\leq \sqrt{\frac2{\pi}}e^{\frac16}.
\end{equation*}
Therefore for some $r_0$ small enough, $F_\nu$ and $G_\nu$ are uniformly bounded on $\Gamma_3$.

\noindent(iv) On the arc $\Gamma_4$. Let $z=r_1 e^{\mathbf{i} \theta}$ with $0< \theta<\pi/2$. 
For fixed $\nu$, as $|z|\to\infty$,
\begin{align*}
J_\nu(\nu z)
=\sqrt{\frac{2}{\pi\nu z}}
\left[\cos \omega(z)
+e^{\nu\Im z}o(1)\right],\quad 
H_\nu^{(1)}(\nu z)=\sqrt{\frac{2}{\pi\nu z}}\left[e^{\mathbf{i} \omega(z)}+e^{-\nu\Im z}o(1) \right],
\end{align*}
where $\omega(z):=\nu z-\nu\pi/2-\pi/4$, see  \cite[Eqs.~(10.7.8) and~(10.2.5)]{NISTHandbook2010}; and
\begin{align*}
\xi(z)=\mathbf{i} z-\mathbf{i}\pi/2+O(z^{-1}),\quad d(z)=e^{-\mathbf{i}\pi/4}z^{1/2}(1+O(z^{-2})).
\end{align*}
Substituting into \eqref{routeB-analytic-functions}, we obtain
\begin{equation}\label{routeB-large-arc}
F_\nu(z)=\frac{1+e^{2\mathbf{i}\omega(z)}}{\sqrt{2\pi}}+o(1),
\qquad
G_\nu(z)=-\mathbf{i}\sqrt{\frac2\pi}+o(1),
\end{equation}
uniformly for $0\leq \theta\leq \pi/2$. Therefore,
$$
\limsup_{|z|\to+\infty} \sup_{z\in\Gamma_4} |F_{\nu}(z)|=\limsup_{|z|\to+\infty} \sup_{z\in\Gamma_4} |G_{\nu}(z)|=\sqrt{2/\pi}.
$$
Consequently,  there exists a constant $C_0$ independent of $\nu$, $r_0$, $r_1$  such that
$$
|F_{\nu}(p)|\leq C_0,\quad |G_{\nu}(p)|\leq C_0,\quad \text{uniformly for}\ p\in \Gamma_D.
$$
Moreover, by the maximum-modulus principle,  for $z\in D_{r_0}^{r_1}$,
\begin{align*}
|F_\nu(z)|\leq \sup_{p\in\Gamma_D} |F_\nu(p)|\leq C_0,\quad |G_\nu(z)|\leq \sup_{p\in\Gamma_D} |G_\nu(p)|\leq C_0.
\end{align*}
Since $r_0$ and $r_1$ are arbitrary, \eqref{routeB-J}-\eqref{routeB-H} hold in $\mathbb{C}_{++}$. This completes the proof.

 \bibliographystyle{siamplain}
 \bibliography{references-nodoi}

\end{document}